\documentclass[a4paper,fleqn]{cas-sc}

\usepackage{mathtools}
\usepackage[numbers,sort&compress]{natbib}
\usepackage{xcolor} 

\def\tsc#1{\csdef{#1}{\textsc{\lowercase{#1}}\xspace}}
\tsc{WGM}
\tsc{QE}

\newtheorem{theorem}{Theorem}[section]
\newtheorem{lemma}[theorem]{Lemma}
\newtheorem{corollary}[theorem]{Corollary}
\newtheorem{proposition}[theorem]{Proposition}
\newtheorem{assumption}[theorem]{Assumption}
\newdefinition{rmk}{Remark}
\newproof{pf}{Proof}
\newproof{pot}{Proof of Theorem \ref{thm:MP}}

\begin{document}
	
	\let\WriteBookmarks\relax
	\let\printorcid\relax
	
	\def\floatpagepagefraction{1}
	\def\textpagefraction{.001}
	
	\shorttitle{Mar\v{c}enko--Pastur Law for Kloosterman Sums}    
	
	\shortauthors{Jiang, Liu and Xi}  
	
	\title [mode = title]{High-Dimensional Sample Covariance Matrices from Kloosterman Sums: A Mar\v{c}enko--Pastur Limit}
	\tnotemark[1]  
	
	\tnotetext[1]{Dandan Jiang acknowledges financial support from the National Natural Science Foundation of China (No. 12571311). Ping Xi is grateful for financial support provided in part by the National Natural Science Foundation of China (No. 12625101), Shaanxi NSF (No. 2025JC-QYCX-002), and the Shaanxi Fundamental Science Research Project for Mathematics and Physics (No. 25JSZ007).}

	
	
	%
	
	\author[1]{Dandan Jiang}
	
	
	
	\ead{jiangdd@xjtu.edu.cn}
	
	

	\author[1]{Shuhang Liu}
	
	
	\ead{suh_liu@stu.xjtu.edu.cn}

	

	\author[1]{Ping Xi}
	\cormark[1]
	\ead{ping.xi@xjtu.edu.cn}
	
	\affiliation[1]{
		organization={School of Mathematics and Statistics, Xi'an Jiaotong University},
		addressline={No. 28, Xianning West Road},
		city={Xi'an},
		postcode={710049},
		state={Shaanxi},
		country={China}
	}

	\cortext[1]{Corresponding author}

	\begin{abstract}\relax
		This paper characterizes the asymptotic spectral behavior of high-dimensional sample covariance matrices constructed from $N$ normalized short sums of Kloosterman sum angles for primes $p_1<\cdots<p_D$. Although the matrix rows are independent, the entries within each row exhibit an intrinsic arithmetic dependence structure arising from deterministically shifted summation intervals of total interval length $B_N$ sharing a common random starting point. To control this dependence, we use uniform correlation estimates for shifted Kloosterman sum angles to derive quantitative second- and fourth-order mixed moment bounds, yielding the quadratic-form concentration needed for the resolvent analysis. Under proportional growth $D/N\to c\in(0,\infty)$ and the condition $B_N^2=o(N\sqrt{p_1})$, we prove that the empirical spectral distribution converges almost surely to the Mar\v{c}enko--Pastur law. We further establish a pointwise quantitative convergence rate in probability for the Stieltjes transform relative to that of the corresponding Mar\v{c}enko--Pastur law, given explicitly by $O_{\mathbb P}(N^{-1}+B_N^2/(N\sqrt{p_1}))$.
	\end{abstract}

	
	\maketitle
	
	\section{Introduction and main results}
	\label{Sec:Introduction}
	
	Kloosterman sums are classical exponential sums arising in analytic number theory and the theory of automorphic forms. For an odd prime $p$ and $m\in\mathbb F_p^\times$, define the normalized Kloosterman sum by
	\begin{equation}\label{eq:Kloosterman}
	\operatorname{Kl}(m,p)
	=p^{-1/2}\sideset{}{^*}\sum_{u\bmod p}
	e\left(\frac{mu+\overline{u}}{p}\right),
	\end{equation}
	where $e(x)=e^{2\pi ix}$, $\overline{u}$ denotes the multiplicative inverse of $u$ modulo $p$,
	and the sum is taken over all primitive residue classes modulo $p$. The sum $\operatorname{Kl}(m,p)$ is real and satisfies the Weil bound $|\operatorname{Kl}(m,p)|\le 2$. By Deligne's construction, the normalized Kloosterman sum can be expressed as the trace of Frobenius acting on the stalk of the rank-two lisse \'etale Kloosterman sheaf
	$\mathcal{K}l$ on $\mathbb G_{m,\mathbb F_p}$:
	\begin{equation}\label{eq:Kloosterman_angle}
		\operatorname{tr}(\operatorname{Frob}_m,\mathcal{K}l)
		=-\operatorname{Kl}(m,p)
		=-2\cos\theta_p(m),
	\end{equation}
	where $\theta_p(m)\in[0,\pi]$ is the uniquely determined Kloosterman sum angle. For $m=0$, we set
	$2\cos\theta_p(0)=\operatorname{Kl}(0,p)=-p^{-1/2}$. Thus $\theta_p$ is defined over the whole $\mathbb F_p$ and extended periodically to $\mathbb Z$, with integer arguments understood modulo $p$. The work of Katz~\cite{Katz1988} on Kloosterman sheaves established the vertical Sato--Tate distribution for these angles: as $p\to\infty$, the set of angles $\{\theta_p(m):m\in\mathbb F_p^\times\}$ becomes equidistributed on $[0,\pi]$ with respect to the Sato--Tate measure $\mathrm d\mu_{\mathrm{ST}}(\theta)=(2/\pi)\sin^2\theta\,\mathrm d\theta$.
	
	When the arguments are restricted to short intervals, Fouvry, Kowalski, Michel, Raju, Rivat and Soundararajan~\cite{FouvryEtAl2017} established Sato--Tate equidistribution for Kloosterman angles over intervals whose lengths exceed $p^{1/2}$ by a factor tending to infinity. Moving beyond equidistribution, Xi~\cite{Xi2017} studied the distribution of short sums of  Kloosterman angles. For a smooth real-valued function $h$ with positive variance under the Sato--Tate measure, define the normalized sum
	\begin{equation}\label{eq:xi}
		\xi(a,H;p)
		=
		\frac{
			\sum_{a<n\le a+H}h(\theta_p(n))
			-
			H\kappa(h)
		}{
			\sqrt{
				H\{\kappa(h^2)-\kappa(h)^2\}
			}
		},
		\qquad
		\kappa(h)
		=
		\frac{2}{\pi}
		\int_0^\pi h(\theta)\sin^2\theta\,\mathrm d\theta.
	\end{equation}
	Here $a\in\mathbb F_p$ denotes the starting point of the interval $(a,a+H]$, interpreted through
	any integer representative of $a$. By periodicity, the sum is independent of the chosen representative. Xi~\cite{Xi2017} established a vertical central limit theorem for $\xi(a,H;p)$ as $p,H\to\infty$ with $\log H=o(\log p)$, where $a$ is uniformly distributed modulo $p$, thus providing a short-interval counterpart, in the statistical sense, to Katz's vertical Sato--Tate distribution theorem. In a related study covering a broader class of arithmetic functions, Perret-Gentil~\cite{PerretGentil2017} established asymptotic normality for short sums of $\ell$-adic trace functions over finite fields, including normalized Kloosterman sums.

	As the number of short intervals grows, a further question is how the corresponding normalized sums behave when considered jointly as components of high-dimensional random vectors. From the perspective of random matrix theory (RMT), the empirical spectral distribution (ESD) of an associated sample covariance matrix provides a way to investigate the spectral properties arising from these high-dimensional vectors, beyond the existing distributional limits for individual short sums. To this end, we construct a random matrix whose rows consist of normalized short sums over consecutive disjoint intervals, with independent random starting points across rows.
  To this end, we introduce the following data:
  \begin{itemize}
  \item    $p_1<\cdots<p_D$ are primes;
  \item For each $1\le k\le D$, let $a_k$ be uniformly distributed on $\mathbb F_{p_k}$, with $a_1,\ldots,a_D$ mutually independent;
   \item $H_1,\ldots,H_N$ are positive integers;
  \item $B_0=0$, $B_j=\sum_{t=1}^{j}H_t$, and $\mathcal I_j=(B_{j-1},B_j]\cap\mathbb Z$. 
  \end{itemize}
Thus $\mathcal I_1,\ldots,\mathcal I_N$ are consecutive, disjoint short intervals of lengths $H_1,\ldots,H_N$. We now define
	\begin{equation}\label{eq:x_kj}
		x_{kj}
		=
		\xi(a_k+B_{j-1},H_j;p_k),
		\qquad
		1\le j\le N.
	\end{equation}
	Writing $\mathbf x_k=(x_{k1},\ldots,x_{kN})$ and $\mathbf X=(\mathbf x_1^\top,\ldots,\mathbf x_D^\top)^\top$, we study the sample covariance matrix
	\begin{equation}\label{eq:sample_cov}
		\mathbf S
		=
		\frac1N\mathbf X\mathbf X^\top .
	\end{equation}	
	The mutual independence of the row vectors $\mathbf x_1,\ldots,\mathbf x_D$ stems from the independent sampling of their starting points, whereas the entries within each row are generally dependent, with this dependence arising from short sums of Kloosterman sums over deterministically shifted intervals sharing a common random starting point.
	We work with a sequence of such matrices indexed by $N$ in a common probability space, with $p_1\to\infty$. The primes, interval lengths, and $D$ may vary with $N$. Throughout this paper, the following high-dimensional asymptotic regime with proportional growth is considered, i.e.,
	\begin{equation}\label{eq:proportional_regime}
		D,N\to\infty,
		\qquad
		\frac{D}{N}
		=
		c_N
		\longrightarrow
		c\in(0,\infty).
	\end{equation}
	Our objective is to characterize the asymptotic spectral behavior of the resulting sample covariance matrix $\mathbf S$ under this regime.
	
	While the classical Mar\v{c}enko--Pastur (M--P) law describes the limiting spectral distribution (LSD) of sample covariance matrices with independent and identically distributed, centered, unit-variance entries \cite{MarchenkoPastur1967}, subsequent studies have investigated the limiting spectral behavior of sample covariance and Gram matrices under various dependence assumptions. Banna and Merlevède~\cite{BannaMerlevede2015} established the almost sure convergence of the ESD for sample covariance matrices associated with stationary weakly dependent sequences, characterizing the limit through an equation involving the spectral density of the underlying process. Banna~\cite{Banna2016} obtained asymptotic spectral results for Gram matrices generated by functionals of $\beta$-mixing processes, allowing dependence across both rows and columns. 
	Yaskov~\cite{Yaskov2022Graph} established the LSD for sample covariance matrices with graph-dependent entries under a sublinear maximum degree and bounded local multiplicity of dominating sets, obtaining necessary and sufficient conditions for the M--P law for $m$-dependent orthonormal elements with sublinear dependence range.
	In contrast to the probabilistic dependence conditions considered in these studies, the within-row dependence in our model arises from short sums of Kloosterman sums over deterministically shifted intervals with a common random starting point.

	Analyzing the asymptotic spectral properties of $\mathbf S$ in \eqref{eq:sample_cov} therefore presents two main challenges: controlling the arithmetic dependence among the entries within each row and incorporating the resulting arithmetic estimates into the limiting spectrum of the high-dimensional sample covariance matrix. To address the first challenge, we use the shifted-angle correlation estimate of Xi~\cite{Xi2017} (see also Fouvry, Kowalski and Michel~\cite{FouvryKowalskiMichel2015} for related cancellation estimates) to derive quantitative second- and fourth-order mixed moment bounds in Lemma~\ref{lem:low_order_moments}, retaining the individual interval-length factors in the arithmetic error terms. 
	To address the second challenge, we apply these bounds to control the mean-square deviations of normalized quadratic forms, establishing the quadratic-form concentration in Proposition~\ref{prop:quadratic_form}, which bridges the arithmetic estimates and the Mar\v{c}enko--Pastur convergence proof carried out via the Stieltjes transform method of Bai and Zhou~\cite{BaiZhou2008} and Yaskov~\cite{Yaskov2016}.
	Summation over the coordinate indices yields a mean-square bound of order $1/N+B_N^2/(N\sqrt{p_1})$, with the arithmetic contribution controlled by the total interval length $B_N$, which directly dictates the growth condition in Theorem~\ref{thm:MP}. Unlike the vertical central limit theorem of Xi~\cite{Xi2017}, the proof of the M--P limit requires only low-order moment estimates and does not require the individual interval lengths to tend to infinity. 
	Under growth assumptions analogous to those in Xi~\cite{Xi2017}, the same correlation estimates
	yield higher-order mixed moment bounds and a joint Gaussian limit for any fixed number of short sums over disjoint intervals, as established in Appendix~\ref{app:Gaussian}.

	To state our main results, we begin by introducing the following standard definitions and notation from RMT. Let $F^{\mathbf S}$ denote the ESD of $\mathbf S$, defined by 
\begin{align*}
F^{\mathbf S}(x)=\frac{1}{D}\sum_{j=1}^D\mathbf1_{\{\lambda_j(\mathbf S)\le x\}}.
\end{align*}
 Here $\lambda_j(\mathbf S)$ is the $j$-th eigenvalue of $\mathbf S$, and $\mathbf1_E$ denotes the indicator of an event $E$. Let $F_c$ be the M--P law with respect to the ratio $c$, whose density on $(0,\infty)$ is given by
	\begin{equation}\label{eq:MP-density}
		f_c(x)
		=
		\frac{\sqrt{(b_c-x)(x-a_c)}}{2\pi cx}
		\mathbf1_{(a_c,b_c)}(x),
	\end{equation}
	where $a_c=(1-\sqrt c)^2$ and $b_c=(1+\sqrt c)^2$ are the lower and upper edges, respectively. When $c>1$, $F_c$ also has a point mass $1-c^{-1}$ at zero. Write $\mathbb C^+=\{z\in\mathbb C:\operatorname{Im}z>0\}$. For $z\in\mathbb C^+$, denote the corresponding Stieltjes transforms by
	\[
	m_{\mathbf S}(z)
	=
	\frac1D\operatorname{tr}
	(\mathbf S-z\mathbf I_D)^{-1},
	\qquad
	m_c(z)
	=
	\int\frac{1}{x-z}\,\mathrm dF_c(x).
	\]
	Here $\mathbf I_D$ is the $D\times D$ identity matrix. The notations $F_{c_N}$ and $m_{c_N}$ refer to the same M--P law and its Stieltjes transform with $c$ replaced by $c_N=D/N$.
	
	We also introduce the following assumption.
	
	\begin{assumption}\label{ass:basic}
		The test function $h$ satisfies the following two conditions:
		\begin{itemize}
		\item[(i)] $h:[0,\pi]\to\mathbb R$ is of class $\mathcal C^\infty([0,\pi])$, supported in a fixed compact interval $[\alpha,\beta]\Subset(0,\pi)$;
		\item[(ii)] $h$ has a positive variance with respect to the Sato--Tate measure, i.e., $\kappa(h^2)>\kappa(h)^2$.
		\end{itemize}
		
	\end{assumption}	
	
	Therefore, given the Assumption \ref{ass:basic} on the test function $h$ and the additional growth conditions specified below, the asymptotic spectrum of $\mathbf S$ under this intra-row arithmetic dependence structure, along with a quantitative convergence rate for the associated Stieltjes transform, is established in the following theorem.

	\begin{theorem}\label{thm:MP}
		Suppose that Assumption~\ref{ass:basic} holds and that, as $N\to\infty$, $c_N\to c\in(0,\infty)$ and $B_N^2/(N\sqrt{p_1})\to0$. Then
		\begin{equation}\label{eq:MP-a.s.}
			F^{\mathbf S}\Longrightarrow F_c
			\qquad\mathrm{a.s.}
		\end{equation}
		where $\Longrightarrow$ denotes weak convergence of probability measures. Moreover, for every fixed $z\in\mathbb C^+$,
		\begin{equation}\label{eq:MP-fixed-z-rate}
			|m_{\mathbf S}(z)-m_{c_N}(z)|
			=O_{\mathbb P} \Big(\frac1N+
			\frac{B_N^2}{N\sqrt{p_1}}\Big).
		\end{equation}
		Here and below, for a deterministic sequence $B>0$, the notation $A=O_{\mathbb P}(B)$ means that $A/B$ is bounded in probability.
	\end{theorem}
	
	\begin{rmk}
		The growth condition in Theorem~\ref{thm:MP} allows a broad range of interval-length configurations. A convenient sufficient condition is given by $\max_{1\le j\le N}H_j=O(p_1^\delta)$ and $N=O(p_1^\gamma)$, with $N\to\infty$, $\delta\ge0$, $\gamma>0$, and $\gamma+2\delta<1/2$, since $B_N\le N\max_{1\le j\le N}H_j$ implies $B_N^2/(N\sqrt{p_1})=O(p_1^{\gamma+2\delta-1/2})\to0$. More generally, the condition also accommodates highly nonuniform interval lengths. For instance, if $N\asymp p_1^{1/4}$, $H_1=N$, and $H_j=1$ for $2\le j\le N$, then $B_N=2N-1$ and $B_N^2/(N\sqrt{p_1})=O(p_1^{-1/4})\to0$.
	\end{rmk}
	
	The remainder of the paper is organized as follows. Section~\ref{Sec:arithmetic} establishes the arithmetic correlation estimates and the resulting low-order mixed moment bounds, leading to quadratic-form concentration. Section~\ref{Sec:proof-main} establishes the Mar\v{c}enko--Pastur limit stated in Theorem~\ref{thm:MP}. Higher-order mixed moments and the corresponding finite-dimensional Gaussian limit are presented in Appendix~\ref{app:Gaussian}.

	\section[Arithmetic moment estimates and quadratic-form concentration]{Arithmetic moment estimates and quadratic-form concentration}
	\label{Sec:arithmetic}

	In this section, we establish the auxiliary results needed for the proof of Theorem~\ref{thm:MP} in Section~\ref{Sec:proof-main} by extending the correlation estimate of Xi~\cite{Xi2017} to centered functions of Kloosterman sum angles, thereby deriving mixed moment bounds that lead to quadratic-form concentration for the subsequent spectral analysis.
	
	First, the representation of the row entries as normalized short sums in \eqref{eq:xi} and \eqref{eq:x_kj} gives, for $1\le k\le D$ and $1\le j\le N$,
	\begin{equation}\label{eq:coordinate-shift-expansion}
		x_{kj}
		=
		\frac{1}{
			\sqrt{H_j\{\kappa(h^2)-\kappa(h)^2\}}
		}
		\sum_{r\in\mathcal I_j}
		\bigl\{
		h(\theta_{p_k}(a_k+r))-\kappa(h)
		\bigr\}.
	\end{equation}
	For any fixed $k$, the entries of $\mathbf x_k$ inherently share the same random starting point $a_k$. Expanding their products and taking expectations over $a_k$ naturally yields averages of products of centered functions evaluated at shifted arguments, with factors corresponding to repeated shifts grouped into powers of the same function. To estimate the averages arising from these mixed moments, we rely on the correlation bound for Chebyshev polynomials provided by Lemma~3 of Xi~\cite{Xi2017}. Applying this result to the affine functions $a\mapsto a+r_l$ yields the following estimate, valid for any fixed $L\ge1$, pairwise incongruent shifts $r_1,\ldots,r_L$ modulo an odd prime $p$, and non-negative integers $\nu_1,\ldots,\nu_L<p$ that are not all zero:
	\begin{equation}\label{eq:Xi_correlation_bound}
		\sideset{}{^{\natural}}\sum_{a(\mathrm{mod}\,p)}
		\prod_{l=1}^L
		U_{\nu_l}(\cos\theta_p(a+r_l))
		\ll_L\sqrt p\prod_{l=1}^L(\nu_l+1).
	\end{equation}
	Here the symbol $\sum^\natural$ restricts the summation to those residue classes $a$ satisfying $a+r_l\not\equiv0\pmod p$ for all $l$. Moreover, the functions $U_\nu$ represent the Chebyshev polynomials of the second kind, defined recursively by
	\[
	U_0(x)=1,\qquad U_1(x)=2x,\qquad
	U_{\nu+1}(x)=2xU_\nu(x)-U_{\nu-1}(x),
	\quad \nu\ge1.
	\]
	Thus, these polynomials can be equivalently expressed as
	\[
	U_\nu(\cos\theta)
	=
	\frac{\sin((\nu+1)\theta)}{\sin\theta},
	\qquad 0<\theta<\pi,
	\]
	with endpoint values extended by continuity. They form an orthonormal basis with respect to the Sato--Tate measure, satisfying
	\[
	\frac2\pi\int_0^\pi
	U_\nu(\cos\theta)U_\mu(\cos\theta)
	\sin^2\theta\,\mathrm d\theta
	=
	\delta_{\nu,\mu},
	\]
	where $\delta_{\nu,\mu}$ denotes the Kronecker symbol, equal to $1$ if $\nu=\mu$ and $0$ otherwise.
	
	While \eqref{eq:Xi_correlation_bound} provides a bound for products of Chebyshev polynomials, the mixed moments arising from \eqref{eq:coordinate-shift-expansion} involve powers of the centered function $h-\kappa(h)$. To bridge this analytical gap, we expand these fixed powers in the Chebyshev basis. The smoothness and support conditions in (i) of Assumption~\ref{ass:basic} guarantee the rapid decay of the expansion coefficients, allowing us to truncate the expansions and apply \eqref{eq:Xi_correlation_bound} while controlling the truncation errors.
	Such approximation procedure yields the uniform correlation estimate in Lemma~\ref{lem:smooth_shifted_correlation}, featuring a product of Sato--Tate moments of $h-\kappa(h)$ as the main term alongside an $O_{M,h}(p^{-1/2})$ error bound uniform in both shifts and multiplicities.
	
	\begin{lemma}\label{lem:smooth_shifted_correlation}
		Suppose the condition \textup{(i)} of Assumption~\ref{ass:basic} holds. Let $M\ge1$ be fixed and $1\le L\le M$. Let $r_1,\ldots,r_L$ be pairwise incongruent modulo an odd prime $p$, and let $t_1,\ldots,t_L$ be positive integers with $t_1+\cdots+t_L\le M$. Then
		\begin{equation}\label{eq:smooth_shifted_correlation}
			\frac1p\sum_{a(\mathrm{mod}\,p)}
			\prod_{l=1}^L
			\bigl\{h(\theta_p(a+r_l))-\kappa(h)\bigr\}^{t_l}
			=
			\prod_{l=1}^L\kappa\bigl((h-\kappa(h))^{t_l}\bigr)
			+O_{M,h}(p^{-1/2}).
		\end{equation}
	\end{lemma}
	\begin{pf}
		For $1\le t\le M$, expand
		\begin{equation}\label{eq:smooth-Chebyshev-expansion}
			\bigl(h(\theta)-\kappa(h)\bigr)^t
			=\sum_{\nu=0}^{\infty}\beta_{t,\nu}U_\nu(\cos\theta),
			\quad
			\beta_{t,\nu}=\frac2\pi\int_0^\pi
			\bigl(h(\theta)-\kappa(h)\bigr)^t
			U_\nu(\cos\theta)\sin^2\theta\,\mathrm d\theta.
		\end{equation}
		Here $\beta_{t,\nu}$ is the Chebyshev coefficient of $(h-\kappa(h))^t$. In particular, $\beta_{t,0}=\kappa((h-\kappa(h))^t)$. By $U_\nu(\cos\theta)\sin\theta=\sin((\nu+1)\theta)$,
		\[
		\beta_{t,\nu}=\frac2\pi\int_0^\pi
		\bigl(h(\theta)-\kappa(h)\bigr)^t
		\sin\theta\sin((\nu+1)\theta)\,\mathrm d\theta.
		\]
		Since $h$ vanishes near $0$ and $\pi$, all even-order derivatives of $(h(\theta)-\kappa(h))^t\sin\theta$ vanish at both endpoints. Repeated integration by parts therefore gives, for every $A>0$,
		\[
		|\beta_{t,\nu}|\ll_{A,M,h}(\nu+1)^{-A},
		\qquad 1\le t\le M.
		\]
		Using $|U_\nu(\cos\theta)|\le\nu+1$, we obtain
		\begin{equation}\label{eq:smooth-coefficient-summability}
			\sum_{\nu=0}^{\infty}(\nu+1)|\beta_{t,\nu}|
			\ll_{M,h}1,
			\qquad
			\sum_{\nu>K}(\nu+1)|\beta_{t,\nu}|
			\ll_{A,M,h}K^{-A}.
		\end{equation}
		The expansion in \eqref{eq:smooth-Chebyshev-expansion} consequently converges uniformly and absolutely on $[0,\pi]$. Take $K=\lfloor p^{1/4}\rfloor$. Since $M$ is fixed, $MK<p$ for all sufficiently large $p$. Replacing each power in \eqref{eq:smooth_shifted_correlation} by its partial Chebyshev sum through degree $K$ changes the normalized average by $O_{A,M,h}(K^{-A})$: indeed, the tails satisfy \eqref{eq:smooth-coefficient-summability}, and all partial sums are uniformly bounded. The at most $L$ residue classes excluded in the restricted sum change this average by $O_{M,h}(p^{-1})$.
		
		The contribution of $\nu_1=\cdots=\nu_L=0$ to the restricted average equals
		\[
		\frac{p-L}{p}\prod_{l=1}^L\beta_{t_l,0}
		=\prod_{l=1}^L\kappa((h-\kappa(h))^{t_l})
		+O_{M,h}(p^{-1}).
		\]
		For all other combinations of indices, \eqref{eq:Xi_correlation_bound} and \eqref{eq:smooth-coefficient-summability} give
		\begin{align*}
			&\frac1p
			\sum_{\substack{0\le\nu_1,\ldots,\nu_L\le K\\
					(\nu_1,\ldots,\nu_L)\ne\mathbf0}}
			\prod_{l=1}^L\beta_{t_l,\nu_l}
			\sideset{}{^{\natural}}\sum_{a(\mathrm{mod}\,p)}
			\prod_{l=1}^LU_{\nu_l}(\cos\theta_p(a+r_l))
			\ll_{M,h}p^{-1/2}
			\prod_{l=1}^L\Big(
			\sum_{\nu=0}^K(\nu+1)|\beta_{t_l,\nu}|\Big)
			\ll_{M,h}p^{-1/2}.
		\end{align*}
		Finally, by \eqref{eq:smooth-coefficient-summability}, $K^{-A}=O(p^{-1/2})$ for $A>2$. Combining these bounds proves \eqref{eq:smooth_shifted_correlation} for sufficiently large $p$. For the finitely many smaller primes, the same estimate follows on enlarging the implied constant, since $h$ is bounded.
	\end{pf}
	We next apply Lemma~\ref{lem:smooth_shifted_correlation} to derive moment estimates for the entries of $\mathbf x_k$. Since the moment expansions involve shifts from $\bigcup_{j=1}^N\mathcal I_j$, applying this lemma requires distinct shifts to be incongruent modulo each $p_k$. This is ensured by $B_N\le p_1$, since for any
	distinct $r,s\in\bigcup_{j=1}^N\mathcal I_j$ and $1\le k\le D$, we have
	\begin{equation}\label{eq:shift-incongruence}
		0<|r-s|\le B_N-1<p_1\le p_k.
	\end{equation}
	Moreover, the growth condition in Theorem~\ref{thm:MP} implies $B_N\le p_1$ for all sufficiently large $N$, since $B_N\ge N$ and
	$B_N/\sqrt{p_1} \le B_N^2/(N\sqrt{p_1}) \to 0$.
	Therefore, Lemma~\ref{lem:low_order_moments} establishes uniform low-order mixed moment estimates for the entries of $\mathbf x_k$, retaining the individual interval-length factors in the arithmetic error bounds.
	\begin{lemma}\label{lem:low_order_moments}
		Suppose that Assumption~\ref{ass:basic} holds and that $B_N\le p_1$ for all sufficiently large $N$. The following estimates hold uniformly in $1\le k\le D$ and all coordinate indices. For $1\le i\le N$,
		\begin{equation}\label{eq:first-moment-polynomial}
			|\mathbb E_{a_k}x_{ki}|\le C\sqrt{H_i/p_k}.
		\end{equation}
		For $1\le i,j\le N$,
		\begin{equation}\label{eq:second-moment-polynomial}
			\mathbb E_{a_k}(x_{ki}x_{kj})
			=\delta_{i,j}+R_{ij}^{(k)},
			\qquad
			|R_{ij}^{(k)}|
			\le C\frac{\sqrt{H_iH_j}}{\sqrt{p_k}}.
		\end{equation}
		Here $\mathbb E_{a_k}$ denotes the expectation over the uniform random starting point $a_k$. Moreover, for $1\le i,j,\ell,m\le N$,
		\begin{equation}\label{eq:fourth-moment-polynomial-refined}
			\mathbb E_{a_k}(x_{ki}x_{kj}x_{k\ell}x_{km})=\delta_{ij}\delta_{\ell m}
			+\delta_{i,\ell}\delta_{j,m}
			+\delta_{i,m}\delta_{j,\ell}
			+\frac1{H_i}\bigg\{
			\frac{\kappa \big((h-\kappa(h))^4\big)}
			{\left(\kappa(h^2)-\kappa(h)^2\right)^2}-3
			\bigg\}\mathbf1_{\{i=j=\ell=m\}}
			+\widetilde R_{ij\ell m}^{(k)},
		\end{equation}
		where
		\begin{equation}\label{eq:fourth-remainder-polynomial-refined}
			|\widetilde R_{ij\ell m}^{(k)}|
			\le C\frac{\sqrt{H_iH_jH_\ell H_m}}{\sqrt{p_k}}.
		\end{equation}
		Here the constant $C$ depends only on $h$.
	\end{lemma}
	
	\begin{pf}
		Fix $1\le k\le D$ and write $p=p_k$. For $1\le i\le N$, applying Lemma~\ref{lem:smooth_shifted_correlation} with $L=1$ and $t_1=1$ to each summand in \eqref{eq:coordinate-shift-expansion} yields
		\begin{equation*}
			|\mathbb E_{a_k}x_{ki}|
			\le
			\frac{1}{\sqrt{H_i\{\kappa(h^2)-\kappa(h)^2\}}}
			\sum_{r\in\mathcal I_i}
			\Big|\frac1p\sum_{a(\mathrm{mod}\,p)}
			\bigl(h(\theta_p(a+r))-\kappa(h)\bigr)\Big|\le C_h\sqrt{H_i/p}.
		\end{equation*}
		This proves \eqref{eq:first-moment-polynomial}.
		
		We next consider the second moment. Using \eqref{eq:coordinate-shift-expansion} and the uniform distribution of $a_k$, we obtain
		\begin{equation}\label{eq:second-moment-direct-expansion}
			\mathbb E_{a_k}(x_{ki}x_{kj})
			=\frac{1}{\sqrt{H_iH_j}\{\kappa(h^2)-\kappa(h)^2\}}\sum_{r\in\mathcal I_i}\sum_{s\in\mathcal I_j}
			\frac1p\sum_{a(\mathrm{mod}\,p)}
			\bigl\{h(\theta_p(a+r))-\kappa(h)\bigr\}
			\bigl\{h(\theta_p(a+s))-\kappa(h)\bigr\}.
		\end{equation}
		There are two possible shift configurations. For $r=s$, disjointness implies $i=j$, and there are precisely $H_i$ choices. Lemma~\ref{lem:smooth_shifted_correlation} with $L=1$, $t_1=2$ yields
		\[
		\frac1p\sum_{a(\mathrm{mod}\,p)}
		\bigl\{h(\theta_p(a+r))-\kappa(h)\bigr\}^2
		=\kappa(h^2)-\kappa(h)^2+O_h(p^{-1/2}).
		\]
		For $r\ne s$, we apply the same lemma with $L=2$, $t_1=t_2=1$. Because $\kappa(h-\kappa(h))=0$, the main term vanishes and the average is $O_h(p^{-1/2})$.
		Since the intervals are disjoint and $|\mathcal I_i|=H_i$, we have $\sum_{r\in\mathcal I_i}\sum_{s\in\mathcal I_j}\mathbf1_{\{r=s\}}=\delta_{i,j}H_i$. The double sum contains $H_iH_j$ terms, and the correlation error is uniformly $O_h(p^{-1/2})$. Thus, using \eqref{eq:second-moment-direct-expansion},
		\[
		\mathbb E_{a_k}(x_{ki}x_{kj})
		=\frac{\delta_{i,j}H_i}{\sqrt{H_iH_j}}
		+O_h \Big(
		\frac{H_iH_j}{\sqrt{H_iH_j}\sqrt p}\Big)
		=\delta_{i,j}+O_h \Big(
		\frac{\sqrt{H_iH_j}}{\sqrt p}\Big).
		\]
		This proves \eqref{eq:second-moment-polynomial}.
		
		We now proceed to the fourth-order moment. Expanding the four factors in \eqref{eq:coordinate-shift-expansion} gives
		\begin{align}\label{eq:fourth-moment-direct-expansion}
			\mathbb E_{a_k}(x_{ki}x_{kj}x_{k\ell}x_{km})
			&=\frac{1}{\{\kappa(h^2)-\kappa(h)^2\}^2
				\sqrt{H_iH_jH_\ell H_m}}\\\notag
			&\quad\times \sum_{\substack{r\in\mathcal I_i,\ s\in\mathcal I_j\\
					t\in\mathcal I_\ell,\ u\in\mathcal I_m}}
			\frac1p\sum_{a(\mathrm{mod}\,p)}
			\bigl\{h(\theta_p(a+r))-\kappa(h)\bigr\}
			\bigl\{h(\theta_p(a+s))-\kappa(h)\bigr\}\\\notag
			&\qquad\qquad \qquad\qquad\qquad\times
			\bigl\{h(\theta_p(a+t))-\kappa(h)\bigr\}
			\bigl\{h(\theta_p(a+u))-\kappa(h)\bigr\}.\notag
		\end{align}
		For each quadruple of shifts, let $r_1,\ldots,r_L$ denote its distinct values, with respective multiplicities $m_1,\ldots,m_L$, so that $m_1+\cdots+m_L=4$. By Lemma~\ref{lem:smooth_shifted_correlation}, the corresponding normalized average equals
		\[
		\prod_{v=1}^{L}\kappa\bigl((h-\kappa(h))^{m_v}\bigr)
		+O_h(p^{-1/2}).
		\]
		If any $m_v=1$, the corresponding factor $\kappa(h-\kappa(h))$ vanishes, and hence the main term is zero. Thus, the only nonzero main terms correspond to $(m_1,m_2)=(2,2)$ and $m_1=4$. For the multiplicity pattern $(m_1,m_2)=(2,2)$, the two distinct shifts form one of the three pairings $r=s\ne t=u$, $r=t\ne s=u$, or $r=u\ne s=t$. For the first pairing, the exact number of ordered choices is
		\[
		\sum_{r\in\mathcal I_i,\ s\in\mathcal I_j,\ t\in\mathcal I_\ell,\ u\in\mathcal I_m}
		\mathbf1_{\{r=s\}}\mathbf1_{\{t=u\}}
		\mathbf1_{\{r\ne t\}}
		=\delta_{i,j}\delta_{\ell,m}H_iH_\ell
		-H_i\mathbf1_{\{i=j=\ell=m\}}.
		\]
		The subtracted term excludes the $H_i$ choices in which all four shifts coincide. The other two pairings follow by permuting the indices. Each pairing contributes $\{\kappa(h^2)-\kappa(h)^2\}^2$, which cancels the same factor in the normalization. After division by $\sqrt{H_iH_jH_\ell H_m}$, the complete $(2,2)$ contribution is
		\begin{equation}\label{eq:fourth-pairing-contribution}
			\delta_{i,j}\delta_{\ell,m}
			+\delta_{i,\ell}\delta_{j,m}
			+\delta_{i,m}\delta_{j,\ell}
			-\frac3{H_i}\mathbf1_{\{i=j=\ell=m\}}.
		\end{equation}
		For the configuration $m_1=4$, all four shifts must coincide. Disjointness of the intervals gives
		\[
		\sum_{r\in\mathcal I_i,\ s\in\mathcal I_j, \
			t\in\mathcal I_\ell,\ u\in\mathcal I_m}
		\mathbf1_{\{r=s=t=u\}}
		=H_i\mathbf1_{\{i=j=\ell=m\}}.
		\]
		Hence this contribution vanishes unless $i=j=\ell=m$. When the indices coincide, the normalization in \eqref{eq:fourth-moment-direct-expansion} contains $\sqrt{H_i^4}=H_i^2$, so Lemma~\ref{lem:smooth_shifted_correlation} with $L=1$ and $t_1=4$ yields the contribution
		\begin{equation}\label{eq:fourfold-coincidence-contribution}
			\frac1{H_i}
			\frac{\kappa\!\big((h-\kappa(h))^4\big)}
			{\big(\kappa(h^2)-\kappa(h)^2\big)^2}
			+O_h\!\Big(\frac{p^{-1/2}}{H_i}\Big).
		\end{equation}
		Combining \eqref{eq:fourth-pairing-contribution} and \eqref{eq:fourfold-coincidence-contribution} gives the three pairing terms and the $H_i^{-1}$ correction in \eqref{eq:fourth-moment-polynomial-refined}.
		
		Finally, Lemma~\ref{lem:smooth_shifted_correlation} gives a uniform $O_h(p^{-1/2})$ error for each ordered quadruple $(r,s,t,u)$. Since there are $H_iH_jH_\ell H_m$ such quadruples, the normalization in \eqref{eq:fourth-moment-direct-expansion} yields
		\[
		|\widetilde R_{ij\ell m}^{(k)}|
		\le C_h\frac{H_iH_jH_\ell H_m}
		{\sqrt{H_iH_jH_\ell H_m}\sqrt p}
		=C_h\frac{\sqrt{H_iH_jH_\ell H_m}}{\sqrt p}.
		\]
		This bound also controls the error corresponding to the multiplicity pattern $m_1=4$, and hence establishes \eqref{eq:fourth-remainder-polynomial-refined}.
	\end{pf}
	
	Furthermore, the mixed moment estimates in Lemma~\ref{lem:low_order_moments} enable us to establish the concentration of quadratic forms required for the analysis of the Stieltjes transform in Section~\ref{Sec:proof-main}.
	In the leave-one-out resolvent approach employed by Bai and Zhou~\cite{BaiZhou2008}, one separates an independent random vector from the remaining data. For the present model, this procedure leads to quadratic forms involving the row vector $\mathbf x_k$ and a random matrix $\mathbf A_N$ determined by the remaining rows of $\mathbf X$. The resulting analysis requires controlling the difference
	\[
	\frac1N\mathbf x_k\mathbf A_N\mathbf x_k^\top
	-\frac1N\operatorname{tr}\mathbf A_N
	\]
	for matrices $\mathbf A_N$ independent of $\mathbf x_k$, whose spectral norms $\|\mathbf A_N\|_2$ are uniformly bounded. Specifically, the second- and fourth-order mixed moment estimates in \eqref{eq:second-moment-polynomial} and \eqref{eq:fourth-moment-polynomial-refined} provide the bounds needed to control the mean square of this difference: the fourth-moment expansion yields a contribution of order $N^{-1}$, while the arithmetic error terms, retaining their dependence on the individual interval lengths, contribute at most $O(B_N^2/(N\sqrt{p_1}))$. 
	
	Consequently, Proposition~\ref{prop:quadratic_form} establishes a mean-square bound uniform in $1\le k\le D$, which can be applied conditionally to the leave-one-out resolvent matrices independent
	of $\mathbf x_k$, thereby providing the concentration estimate needed in the subsequent resolvent analysis.

	\begin{proposition}\label{prop:quadratic_form}
		Suppose that Assumption~\ref{ass:basic} holds and that $B_N\le p_1$ for all sufficiently large $N$. Let $\mathbf A_N=(A_{ij})_{1\le i,j\le N} \in\mathbb C^{N\times N}$ be deterministic, or random and independent of $\mathbf x_k$, and suppose that $\|\mathbf A_N\|_2\le C_0$ almost surely for some fixed constant $C_0>0$. Then, for $1\le k\le D$,
		\begin{equation}\label{eq:quadratic-form-L2-bound}
			\mathbb E\bigg[
			\Big|
			\frac1N\mathbf x_k\mathbf A_N\mathbf x_k^\top
			-\frac1N\operatorname{tr}\mathbf A_N
			\Big|^2
			\Bigm|\mathbf A_N
			\bigg]
			\le
			C_{h,C_0}
			\Big(
			\frac1N+\frac{B_N^2}{N\sqrt{p_1}}
			\Big)
		\end{equation}
		almost surely. The conditional expectation is replaced by the ordinary expectation when $\mathbf A_N$ is deterministic.
	\end{proposition}

	\begin{pf}
		We first take $\mathbf A_N$ to be deterministic. The random case follows by conditioning on $\mathbf A_N$, since it is independent of $\mathbf x_k$. As $\mathbf x_k$ is real-valued,
		\begin{equation}\label{eq:quadratic-form-second-moment}
			\mathbb E_{a_k}\Big|
			\frac1N\mathbf x_k\mathbf A_N\mathbf x_k^\top
			-\frac1N\operatorname{tr}\mathbf A_N\Big|^2
			=\frac1{N^2}\sum_{i,j,\ell,m=1}^N
			A_{ij}\overline{A_{\ell m}}\,
			\mathbb E_{a_k} \big[
			(x_{ki}x_{kj}-\delta_{i,j})
			(x_{k\ell}x_{km}-\delta_{\ell, m})\big].
		\end{equation}
		By Lemma~\ref{lem:low_order_moments},
		\begin{align}\label{eq:centered-fourth-expansion}
			&\mathbb E_{a_k}\big[(x_{ki}x_{kj}-\delta_{i,j})
			(x_{k\ell}x_{km}-\delta_{\ell,m})\big]\\
			&\quad=\delta_{i,\ell}\delta_{j,m}
			+\delta_{i,m}\delta_{j,\ell}
			+\frac1{H_i}\left\{
			\frac{\kappa((h-\kappa(h))^4)}
			{(\kappa(h^2)-\kappa(h)^2)^2}-3
			\right\}\mathbf1_{\{i=j=\ell=m\}}
			+\widetilde R_{ij\ell m}^{(k)}
			-\delta_{i,j}R_{\ell m}^{(k)}
			-\delta_{\ell,m}R_{ij}^{(k)}.\notag
		\end{align}
		We use $\|\mathbf A_N\|_F^2=\sum_{i,j=1}^N|A_{ij}|^2$ for the squared Frobenius norm. For the first pairing term, the constraints $i=\ell$ and $j=m$ reduce the fourfold sum in \eqref{eq:quadratic-form-second-moment} to
		\begin{equation}\label{eq:first-pairing-bound}
			\frac1{N^2}\sum_{i,j,\ell,m=1}^N
			A_{ij}\overline{A_{\ell m}}\delta_{i,\ell}\delta_{j,m}
			=\frac1{N^2}\sum_{i,j=1}^N|A_{ij}|^2
			=\frac{\|\mathbf A_N\|_F^2}{N^2}
			\le\frac{\|\mathbf A_N\|^2}{N}\le\frac C N.
		\end{equation}
		For the second pairing, $i=m$ and $j=\ell$. By Cauchy--Schwarz,
		\begin{equation}\label{eq:second-pairing-bound}
				\frac1{N^2}\Big|\sum_{i,j,\ell,m=1}^N A_{ij}\overline{A_{\ell m}}\delta_{i,m}\delta_{j,\ell}\Big|
				=\frac1{N^2}\Big|\sum_{i,j=1}^NA_{ij}\overline{A_{ji}}\Big|
				\le\frac{\|\mathbf A_N\|_F^2}{N^2}
				\le\frac C N.
		\end{equation}
		Here and below we use $\|\mathbf A_N\|_F^2\le N\|\mathbf A_N\|^2$. The fourth-order diagonal correction is supported on $i=j=\ell=m$. Since $H_i\ge1$ and the coefficient depending on $h$ is finite,
		\begin{equation}\label{eq:diagonal-correction-bound}
			\frac C{N^2}\sum_{i=1}^N\frac{|A_{ii}|^2}{H_i}
			\le\frac C{N^2}\sum_{i=1}^N|A_{ii}|^2
			\le\frac C{N^2}\|\mathbf A_N\|_F^2
			\le\frac C N.
		\end{equation}
		For the arithmetic remainder, retain the interval lengths in the estimate of Lemma~\ref{lem:low_order_moments}. Cauchy--Schwarz gives
		\[
		\sum_{i,j=1}^N|A_{ij}|\sqrt{H_iH_j}
		\le\Big(\sum_{i,j=1}^N|A_{ij}|^2\Big)^{1/2}
		\Big(\sum_{i,j=1}^NH_iH_j\Big)^{1/2}
		=\|\mathbf A_N\|_F B_N
		\le\sqrt N\|\mathbf A_N\|B_N
		\le C\sqrt N B_N.
		\]
		Consequently,
		\begin{equation}\label{eq:fourth-remainder-bound}
			\frac1{N^2}\Big|\sum_{i,j,\ell,m=1}^N
			A_{ij}\overline{A_{\ell m}}\widetilde R_{ij\ell m}^{(k)}\Big|
			\le\frac C{N^2\sqrt{p_k}}
			\Big(\sum_{i,j=1}^N|A_{ij}|\sqrt{H_iH_j}\Big)^2
			\le C\frac{B_N^2}{N\sqrt{p_k}}
			\le C\frac{B_N^2}{N\sqrt{p_1}}.
		\end{equation}
		The term involving $\delta_{i,j}R_{\ell m}^{(k)}$
		is bounded, again by Cauchy--Schwarz, as
		\begin{equation}\label{eq:second-remainder-bound}
			\begin{aligned}
				\frac1{N^2}\Big|\sum_{i,j,\ell,m=1}^N
				A_{ij}\overline{A_{\ell m}}\delta_{i,j}R_{\ell m}^{(k)}\Big|
				&\le\frac C{N^2\sqrt{p_k}}
				\Big(\sum_{i=1}^N|A_{ii}|\Big)
				\Big(\sum_{\ell,m=1}^N|A_{\ell m}|\sqrt{H_\ell H_m}\Big)\\
				&\le\frac C{N^2\sqrt{p_k}}
				\big(\sqrt N\|\mathbf A_N\|_F\big)
				\big(\|\mathbf A_N\|_F B_N\big)
				\le\frac{CB_N}{N^{3/2}\sqrt{p_k}}\|\mathbf A_N\|_F^2
				\le C\frac{B_N}{\sqrt{Np_k}}.
			\end{aligned}
		\end{equation}
		Interchanging the index pairs $(i,j)$ and $(\ell,m)$ gives the same bound for the term containing $\delta_{\ell,m}R_{ij}^{(k)}$. Since $B_N=\sum_{j=1}^N H_j\ge N$ and $p_k\ge p_1$, the remaining second-moment errors are bounded by $CB_NN^{-1/2}p_k^{-1/2}\le CB_N^2N^{-1}p_1^{-1/2}$. Combining the preceding four estimates yields
		\begin{equation}\label{eq:quadratic-form-L2-raw}
			\mathbb E_{a_k}\Big|
			\frac1N\mathbf x_k\mathbf A_N\mathbf x_k^\top
			-\frac1N\operatorname{tr}\mathbf A_N\Big|^2
			\le C\Big(\frac1N+\frac{B_N^2}{N\sqrt{p_1}}\Big),
		\end{equation}
		which proves \eqref{eq:quadratic-form-L2-bound}. Conditioning on $\mathbf A_N$ proves the same estimate for random matrices independent of $\mathbf x_k$. Finally, $N\to\infty$ and $B_N^2/(N\sqrt{p_1})\to0$ make the right-hand side vanish. Markov's inequality then gives the asserted convergence in probability.
	\end{pf}

	\section{Proof of Theorem~\ref{thm:MP}}\label{Sec:proof-main}
	
	This section details the proof of Theorem~\ref{thm:MP} following the Stieltjes transform method of Bai and Zhou~\cite{BaiZhou2008}. The analysis proceeds by first controlling the fluctuations of $m_{\mathbf S}(z)$ around $\mathbb E[m_{\mathbf S}(z)]$ via a martingale decomposition of leave-one-out resolvent traces and then deriving an approximate M--P equation for $\mathbb E[m_{\mathbf S}(z)]$ through the Schur complement identity. In both steps, Proposition~\ref{prop:quadratic_form} is applied conditionally to quadratic forms involving $\mathbf x_k$ and resolvent matrices constructed from the remaining rows of $\mathbf X$, which are independent of $\mathbf x_k$. 
	Combining these estimates yields the stated convergence rate for the Stieltjes transform and the almost sure convergence of the ESD for $\mathbf S$.

	Fix $z=u+iv\in\mathbb C^+$ with $v\ge v_0>0$. Constants $C_z$ may depend on the fixed $z$ and $h$, but not on $N$, $D$, or $k$. The same notation may denote different constants at different steps.

	\medskip
	\noindent\emph{Concentration.}
	Let $\mathbb E_k[\cdot]$ denote the conditional expectation with respect to the $\sigma$-algebra generated by $\{\mathbf x_1,\ldots,\mathbf x_k\}$. Let $\mathbf X_{\neg k}$ be the matrix obtained from $\mathbf X$ with the $k$-th row $\mathbf x_k$ removed, and set
	\[
	\mathbf S_{\neg k,\neg k}
	\coloneqq
	\frac1N
	\mathbf X_{\neg k}\mathbf X_{\neg k}^{\top}.
	\]
	Thus $\mathbf S_{\neg k,\neg k}$ is obtained from $\mathbf S$ by deleting its $k$-th row and $k$-th column and is independent of $\mathbf x_k$. Since $\operatorname{tr}(\mathbf S_{\neg k,\neg k}-z\mathbf I_{D-1})^{-1}$ does not depend on $\mathbf x_k$, the martingale difference decomposition gives
	\begin{equation}\label{eq:martingale-stieltjes}
		m_{\mathbf S}(z)-\mathbb E[m_{\mathbf S}(z)]
		=\frac1D\sum_{k=1}^D\gamma_k,
		\qquad
		\gamma_k
		\coloneqq(\mathbb E_k-\mathbb E_{k-1})
		\left[
		\operatorname{tr}(\mathbf S-z\mathbf I_D)^{-1}
		-
		\operatorname{tr}
		(\mathbf S_{\neg k,\neg k}-z\mathbf I_{D-1})^{-1}
		\right].
	\end{equation}
	To bound $\gamma_k$, we use Theorem~A.5 together with Eq.~(A.1.12) of Bai and Silverstein~\cite{bai2010spectral}. Applied to the Hermitian matrix $\mathbf S$ and the matrix obtained by deleting its $k$-th row and column, they give
	\begin{equation}\label{eq:resolvent-trace-minor}
		\left|
		\operatorname{tr}(\mathbf S-z\mathbf I_D)^{-1}
		-
		\operatorname{tr}
		(\mathbf S_{\neg k,\neg k}-z\mathbf I_{D-1})^{-1}
		\right|
		\le \frac1v .
	\end{equation}
	Hence $|\gamma_k|\le2/v$. Applying Lemma~2.12 of Bai and Silverstein~\cite{bai2010spectral}, the extended Burkholder inequality for complex martingale difference sequences, we obtain
	\begin{align}
		\mathbb E
		\left|
		m_{\mathbf S}(z)-\mathbb E[m_{\mathbf S}(z)]
		\right|^4
		&\le
		\frac{C}{D^4}
		\mathbb E
		\Big(
		\sum_{k=1}^D|\gamma_k|^2
		\Big)^2
		\le
		\frac{C}{D^2v^4}.
		\label{eq:centered-stieltjes-fourth}
	\end{align}	
	
	To obtain a sharper variance bound, define
	\[
	\mathbf B_k(z)
	=
	\mathbf X_{\neg k}^{\top}
	(\mathbf S_{\neg k,\neg k}-z\mathbf I_{D-1})^{-1}
	\mathbf X_{\neg k},
	\qquad
	\mathbf B_k'(z)
	=
	\mathbf X_{\neg k}^{\top}
	(\mathbf S_{\neg k,\neg k}-z\mathbf I_{D-1})^{-2}
	\mathbf X_{\neg k}.
	\]
	The prime in $\mathbf B_k'(z)$ denotes differentiation with respect to $z$. Both matrices are independent of $\mathbf x_k$. By the inverse matrix formula and the corresponding block decomposition,
	\begin{equation}\label{eq:trace-difference-schur}
		\operatorname{tr}(\mathbf S-z\mathbf I_D)^{-1}
		-
		\operatorname{tr}
		(\mathbf S_{\neg k,\neg k}-z\mathbf I_{D-1})^{-1}
		=
		\frac{
			1+N^{-2}\mathbf x_k\mathbf B_k'(z)\mathbf x_k^\top
		}{
			N^{-1}\mathbf x_k\mathbf x_k^\top-z
			-N^{-2}\mathbf x_k\mathbf B_k(z)\mathbf x_k^\top
		}.	
	\end{equation}
	
	A singular-value decomposition of $\mathbf X_{\neg k}$ yields $\|N^{-1}\mathbf B_k(z)\| \le 1+|z|/v_0$ and $\|N^{-1}\mathbf B_k'(z)\| \le 1/v_0+|z|/v_0^2$. This follows from the fact that the nonzero eigenvalues of $N^{-1}\mathbf B_k(z)$ and $N^{-1}\mathbf B_k'(z)$ are given by $\lambda/(\lambda-z)$ and $\lambda/(\lambda-z)^2$, respectively, for $\lambda\in\sigma(\mathbf S_{\neg k,\neg k})$. Put
	\[
	b_k(z)
	\coloneqq
	\frac1N\mathbf x_k\mathbf x_k^\top-z
	-\frac1{N^2}\mathbf x_k\mathbf B_k(z)\mathbf x_k^\top,
	\qquad
	\widetilde b_k(z)
	\coloneqq
	1-z-\frac1{N^2}\operatorname{tr}\mathbf B_k(z).
	\]
	Since $\mathbf S_{\neg k,\neg k}$ is positive semidefinite,
	\[
	\operatorname{Im}\mathbf B_k(z)
	=
	v\,\mathbf X_{\neg k}^{\top}
	(\mathbf S_{\neg k,\neg k}-z\mathbf I)^{-1}
	(\mathbf S_{\neg k,\neg k}-\overline z\mathbf I)^{-1}
	\mathbf X_{\neg k}
	\succeq0.
	\]
	Consequently, $\operatorname{Im}b_k(z)\le-v$ and $\operatorname{Im}\widetilde b_k(z)\le-v$, which imply
	$|b_k(z)|^{-1}\le v_0^{-1}$ and $|\widetilde b_k(z)|^{-1}\le v_0^{-1}.$ Moreover, the preceding spectral norm bound yields
	$\big|1+N^{-2}\operatorname{tr}\mathbf B_k'(z)\big|\le C_z.$ Using the preceding bounds and \eqref{eq:trace-difference-schur}, we obtain
	\begin{equation}\label{eq:trace-difference-bound}
		\begin{aligned}
			&\Big|
			\frac{1+N^{-2}\mathbf x_k\mathbf B_k'(z)
				\mathbf x_k^\top}{b_k(z)}
			-
			\frac{1+N^{-2}\operatorname{tr}\mathbf B_k'(z)}
			{\widetilde b_k(z)}
			\Big|\\
			&\quad=\Big|
			\frac{N^{-2}\bigl(
				\mathbf x_k\mathbf B_k'(z)\mathbf x_k^\top
				-\operatorname{tr}\mathbf B_k'(z)\bigr)}
			{b_k(z)}
			+\frac{
				\bigl(1+N^{-2}\operatorname{tr}\mathbf B_k'(z)\bigr)
				\bigl(\widetilde b_k(z)-b_k(z)\bigr)}
			{b_k(z)\widetilde b_k(z)}
			\Big|
			\\
			&\quad\le \frac1{v_0}
			\left|
			N^{-2}\mathbf x_k\mathbf B_k'(z)\mathbf x_k^\top
			-N^{-2}\operatorname{tr}\mathbf B_k'(z)
			\right|
			+C_z|b_k(z)-\widetilde b_k(z)|.	
		\end{aligned}	
	\end{equation}
	Here
	\begin{align*}
		b_k(z)-\widetilde b_k(z)
		&=
		\Big(
		\frac1N\mathbf x_k\mathbf x_k^\top-1
		\Big)-
		\Big(
		\frac1{N^2}\mathbf x_k\mathbf B_k(z)\mathbf x_k^\top
		-
		\frac1{N^2}\operatorname{tr}\mathbf B_k(z)
		\Big).
	\end{align*}
	Since $\mathbf B_k(z)$ and $\mathbf B_k'(z)$ are measurable with respect to $\mathbf X_{\neg k}$ and independent of $\mathbf x_k$, Proposition~\ref{prop:quadratic_form} applies conditionally on $\mathbf X_{\neg k}$ with $\mathbf A_N=\mathbf I_N$, $\mathbf A_N=N^{-1}\mathbf B_k(z)$, and $\mathbf A_N=N^{-1}\mathbf B_k'(z)$. Their spectral norms are uniformly bounded for fixed $z\in\mathbb C^+$ with $v\ge v_0$. It follows that
	\[
	\begin{aligned}
		&\mathbb E
		\Big[
		\Big|
		\frac1{N^2}
		\mathbf x_k\mathbf B_k'(z)\mathbf x_k^\top
		-
		\frac1{N^2}\operatorname{tr}\mathbf B_k'(z)
		\Big|^2
		\bigm|\mathbf X_{\neg k}
		\Big]\le
		C_z
		\Big(
		N^{-1}+\frac{B_N^2}{N\sqrt{p_1}}
		\Big).
	\end{aligned}
	\]
	Substituting the expression for $b_k(z)-\widetilde b_k(z)$ and applying $|u+v|^2\le 2|u|^2+2|v|^2$, we obtain the following conditional bound:
	\[
	\begin{aligned}
		&\mathbb E\bigl[|b_k(z)-\widetilde b_k(z)|^2
		\bigm|\mathbf X_{\neg k}\bigr]\\
		&\le 2\mathbb E\Big[\big|
		\frac1N\mathbf x_k\mathbf I_N\mathbf x_k^\top-1
		\big|^2\bigm|\mathbf X_{\neg k}\Big]
		+2\mathbb E\Big[\big|
		\frac1N\mathbf x_k(N^{-1}\mathbf B_k(z))\mathbf x_k^\top
		-\frac1N\operatorname{tr}(N^{-1}\mathbf B_k(z))
		\big|^2\bigm|\mathbf X_{\neg k}\Big]
		\le C_z\Big(\frac1N+
		\frac{B_N^2}{N\sqrt{p_1}}\Big).
	\end{aligned}
	\]
	Combining these bounds with \eqref{eq:trace-difference-bound} and taking expectations gives
	\begin{align}
		&\mathbb E
		\Big|
		\frac{
			1+N^{-2}\mathbf x_k\mathbf B_k'(z)\mathbf x_k^\top
		}{b_k(z)}
		-
		\frac{
			1+N^{-2}\operatorname{tr}\mathbf B_k'(z)
		}{\widetilde b_k(z)}
		\Big|^2
		\le
		C_z
		\Big(
		N^{-1}+\frac{B_N^2}{N\sqrt{p_1}}
		\Big).
		\label{eq:trace-difference-L2}
	\end{align}
	
	Since $[1+N^{-2}\operatorname{tr}\mathbf B_k'(z)]\widetilde b_k(z)^{-1}$ depends only on $\mathbf X_{\neg k}$ and $\mathbf x_k$ is independent of $\mathbf X_{\neg k}$, its conditional expectations under $\mathbb E_k$ and $\mathbb E_{k-1}$ coincide. Applying $\mathbb E_k-\mathbb E_{k-1}$ to \eqref{eq:trace-difference-schur} and using \eqref{eq:martingale-stieltjes} therefore gives
	\[
	\gamma_k
	=
	(\mathbb E_k-\mathbb E_{k-1})
	\Big[
	\frac{
		1+N^{-2}\mathbf x_k\mathbf B_k'(z)\mathbf x_k^\top
	}{b_k(z)}
	-
	\frac{
		1+N^{-2}\operatorname{tr}\mathbf B_k'(z)
	}{\widetilde b_k(z)}
	\Big].
	\]
	Since $\mathbb E_k-\mathbb E_{k-1}$ is an orthogonal projection in $L^2$, \eqref{eq:trace-difference-L2} yields
	\begin{align*}
		\mathbb E|\gamma_k|^2
		&\le
		\mathbb E
		\Big|
		\frac{
			1+N^{-2}\mathbf x_k\mathbf B_k'(z)\mathbf x_k^\top
		}{b_k(z)}
		-
		\frac{
			1+N^{-2}\operatorname{tr}\mathbf B_k'(z)
		}{\widetilde b_k(z)}
		\Big|^2
		\le
		C_z
		\Big(
		N^{-1}+\frac{B_N^2}{N\sqrt{p_1}}
		\Big).
	\end{align*}
	The orthogonality of the martingale differences $\gamma_1,\ldots,\gamma_D$ now gives
	\begin{equation}
		\label{eq:centered-stieltjes-variance}
		\mathbb E
		\left|
		m_{\mathbf S}(z)-\mathbb E[m_{\mathbf S}(z)]
		\right|^2
		=
		\frac1{D^2}\sum_{k=1}^D\mathbb E|\gamma_k|^2
		\le
		\frac{C_z}D
		\Big(
		N^{-1}+\frac{B_N^2}{N\sqrt{p_1}}
		\Big).
	\end{equation}
	Since $D\asymp N$, combining \eqref{eq:centered-stieltjes-variance} with Chebyshev's inequality yields
	\begin{equation}\label{eq:centered-stieltjes-rate}
		m_{\mathbf S}(z)-\mathbb E[m_{\mathbf S}(z)]
		=O_{\mathbb P}\bigg(
		\Big[\frac1D\Big(\frac1N+
		\frac{B_N^2}{N\sqrt{p_1}}\Big)\Big]^{1/2}\bigg)
		=O_{\mathbb P}\Big(\frac1N+
		\frac{B_N}{Np_1^{1/4}}\Big)
		=O_{\mathbb P}\Big(\frac1N+
		\frac{B_N^2}{N\sqrt{p_1}}\Big),
	\end{equation}
	where the last step uses $x\le1+x^2$ for $x=B_Np_1^{-1/4}$. To establish almost sure convergence, we make the dependence on $N$ explicit by writing $\{\mathbf S_N\}_{N\ge1}$ for the sequence of sample covariance matrices with row dimensions $D_N\asymp N$, and apply the fourth-moment bound \eqref{eq:centered-stieltjes-fourth}.
	For every $\eta>0$, Markov's inequality gives
	\[
	\sum_{N=1}^{\infty}
	\mathbb P\Big(
	|m_{\mathbf S_N}(z)
	-\mathbb E[m_{\mathbf S_N}(z)]|>\eta
	\Big)\le
	\frac{C}{v^4\eta^4}
	\sum_{N=1}^{\infty}\frac1{D_N^2}
	<\infty,
	\]
	where the last inequality follows from $D_N\asymp N$. Applying the Borel--Cantelli lemma for $\eta=1/q$ with integers $q\ge1$, yields
	\begin{equation}\label{eq:centered-stieltjes-as}
		m_{\mathbf S_N}(z)
		-\mathbb E[m_{\mathbf S_N}(z)]
		\longrightarrow0
		\qquad\mathrm{a.s.}
	\end{equation}

	\medskip
	\noindent\emph{Mean convergence.} By the inverse matrix formula, Theorem~A.4 of Bai and Silverstein~\cite{bai2010spectral}, we have
	\begin{equation}\label{eq:schur-stieltjes}
		m_{\mathbf S}(z)
		=
		\frac1D\sum_{k=1}^D
		\frac{1}{
			N^{-1}\mathbf x_k\mathbf x_k^\top
			-z
			-N^{-2}\mathbf x_k\mathbf B_k(z)\mathbf x_k^\top}.
	\end{equation}
	Set
	\begin{equation}\label{eq:epsilon-new}
		\varepsilon_k
		=
		\frac1N\mathbf x_k\mathbf x_k^\top-1
		-
		\frac1{N^2}\mathbf x_k\mathbf B_k(z)\mathbf x_k^\top
		+
		c_N\bigl(1+z\mathbb E[m_{\mathbf S}(z)]\bigr).
	\end{equation}
	We write $\varepsilon_k=A_k-J_{1k}-J_{2k},$ where
	\begin{equation}\label{def_AkJ1kJ2k}
		A_k
		\coloneqq\frac1N\mathbf x_k\mathbf x_k^\top-1,
		\quad
		J_{1k}
		\coloneqq\frac1{N^2}\mathbf x_k\mathbf B_k(z)\mathbf x_k^\top
		-\frac1{N^2}\operatorname{tr}\mathbf B_k(z),
		\quad
		J_{2k}
		\coloneqq\frac1{N^2}\operatorname{tr}\mathbf B_k(z)
		-c_N\bigl(1+z\mathbb E[m_{\mathbf S}(z)]\bigr).
	\end{equation}
	
	For $A_k=N^{-1}\sum_{i=1}^N(x_{ki}^2-1)$,
	Lemma~\ref{lem:low_order_moments} with
	$(i,j,\ell,m)=(i,i,j,j)$ gives
	\[
	\big|\mathbb E[(x_{ki}^2-1)(x_{kj}^2-1)]\big|
	\le C\delta_{i,j}(1+H_i^{-1})
	+\frac{C}{\sqrt{p_k}}(H_iH_j+H_i+H_j).
	\]
	Consequently,
	\begin{align}\label{eq:Ak-new}
		\mathbb E|A_k|^2
		&=\frac1{N^2}\sum_{i,j=1}^N
		\mathbb E[(x_{ki}^2-1)(x_{kj}^2-1)]\\\notag
		&\le\frac C{N^2}\Big(
		N+\sum_{i=1}^NH_i^{-1}
		+\frac{B_N^2+2NB_N}{\sqrt{p_k}}\Big)
		\le C\Big(\frac1N+
		\frac{B_N^2}{N^2\sqrt{p_k}}\Big)
		\le C\Big(\frac1N+
		\frac{B_N^2}{N\sqrt{p_1}}\Big).
	\end{align}	
	Here we used $H_i\ge1$, $B_N\ge N$, and $p_k\ge p_1$; the bounds are uniform in $k$.
	
	For the analysis of $J_{1k}$, note that $\mathbf B_k(z)$ is measurable with respect to $\mathbf X_{\neg k}$, which is independent of $\mathbf x_k$. Consequently, $\mathbf B_k(z)$ is independent of $\mathbf x_k$. A singular-value decomposition of $\mathbf X_{\neg k}$ then yields
	\begin{equation}\label{eq:Bk-norm}
		\big\|
		\frac1N\mathbf B_k(z)
		\big\|
		=
		\max_{\lambda\in\sigma(\mathbf S_{\neg k,\neg k})}
		\Big|\frac{\lambda}{\lambda-z}\Big|
		\le
		1+\frac{|z|}{v}
		\le
		1+\frac{|z|}{v_0}.
	\end{equation}
	Since $\|N^{-1}\mathbf B_k(z)\|\le C_z$ and $N^{-1}\mathbf B_k(z)$ is independent of $\mathbf x_k$, Proposition~\ref{prop:quadratic_form}, conditioned on $\mathbf X_{\neg k}$, gives
	\begin{equation}\label{eq:J1-new}
		\mathbb E\bigl[|J_{1k}|^2\bigm|\mathbf X_{\neg k}\bigr]
		=\mathbb E\Big[\Big|\frac1N
		\mathbf x_k(N^{-1}\mathbf B_k(z))\mathbf x_k^\top
		-\frac1N\operatorname{tr}(N^{-1}\mathbf B_k(z))
		\Big|^2\bigm|\mathbf X_{\neg k}\Big]
		\le C_z\Big(\frac1N+
		\frac{B_N^2}{N\sqrt{p_1}}\Big).
	\end{equation}
	Taking expectations yields the same bound for $\sup_{1\le k\le D}\mathbb E|J_{1k}|^2$. For $J_{2k}$, cyclic invariance of the trace and $\mathbf S_{\neg k,\neg k}=N^{-1}\mathbf X_{\neg k}\mathbf X_{\neg k}^{\top}$ give
	\begin{align}
		\frac1{N^2}\operatorname{tr}\mathbf B_k(z)
		&=\frac1{N^2}\operatorname{tr}\Big[
		\mathbf X_{\neg k}^{\top}
		(\mathbf S_{\neg k,\neg k}-z\mathbf I_{D-1})^{-1}
		\mathbf X_{\neg k}\Big]\nonumber\\
		&=\frac1N\operatorname{tr}\Big[
		\mathbf S_{\neg k,\neg k}
		(\mathbf S_{\neg k,\neg k}-z\mathbf I_{D-1})^{-1}
		\Big]
		=\frac{D-1}{N}
		\bigl(1+z\,m_{\mathbf S_{\neg k,\neg k}}(z)\bigr),
		\label{eq:trace-Bk}
	\end{align}
	where $m_{\mathbf S_{\neg k,\neg k}}(z)\coloneqq(D-1)^{-1}\operatorname{tr}(\mathbf S_{\neg k,\neg k}-z\mathbf I_{D-1})^{-1}$ and the last equality follows from the identity $\mathbf A(\mathbf A-z\mathbf I)^{-1}=\mathbf I+z(\mathbf A-z\mathbf I)^{-1}$. Substituting \eqref{eq:trace-Bk} into the definition of $J_{2k}$, we obtain
	\begin{align*}
		J_{2k}
		&=-\frac1N+\frac zN\left[
		\operatorname{tr}(\mathbf S_{\neg k,\neg k}-z\mathbf I)^{-1}
		-\mathbb E\operatorname{tr}(\mathbf S-z\mathbf I)^{-1}
		\right]\\
		&=-\frac1N+\frac zN\left[
		\operatorname{tr}(\mathbf S_{\neg k,\neg k}-z\mathbf I)^{-1}
		-\operatorname{tr}(\mathbf S-z\mathbf I)^{-1}\right]
		+c_Nz\bigl[m_{\mathbf S}(z)-\mathbb Em_{\mathbf S}(z)\bigr].
	\end{align*}
	By \eqref{eq:resolvent-trace-minor},
	\begin{equation}\label{eq:J2-pointwise}
		|J_{2k}|\le\frac1N\Big(1+\frac{|z|}{v}\Big)
		+c_N|z|\left|m_{\mathbf S}(z)-\mathbb Em_{\mathbf S}(z)\right|
		\le\frac{C_z}{N}+C_z\left|m_{\mathbf S}(z)-\mathbb Em_{\mathbf S}(z)\right|.
	\end{equation}
	Using \eqref{eq:J2-pointwise}, Cauchy--Schwarz, and \eqref{eq:centered-stieltjes-fourth}, we obtain
	\begin{equation}\label{eq:J2-new}
		\mathbb E|J_{2k}|^2
		\le\frac{C_z}{N^2}
		+C_z\mathbb E\bigl|
		m_{\mathbf S}(z)
		-\mathbb Em_{\mathbf S}(z)
		\bigr|^2
		\le\frac{C_z}{N^2}
		+C_z\Big(
		\mathbb E\bigl|
		m_{\mathbf S}(z)
		-\mathbb Em_{\mathbf S}(z)
		\bigr|^4
		\Big)^{1/2}
		\le\frac{C_z}{N^2}
		+\frac{C_z}{D}
		\le\frac{C_z}{N},	
	\end{equation}
	where the last inequality follows from $D\asymp N$. Since $\varepsilon_k=A_k-J_{1k}-J_{2k}$, $|\varepsilon_k|^2\le3(|A_k|^2+|J_{1k}|^2+|J_{2k}|^2)$. Combining \eqref{eq:Ak-new}, \eqref{eq:J1-new}, and \eqref{eq:J2-new} gives
	\begin{equation}
		\label{eq:epsilon-new-bound}
		\sup_{1\le k\le D}\mathbb E|\varepsilon_k|^2
		\le
		3\sup_{1\le k\le D}
		\left(
		\mathbb E|A_k|^2+
		\mathbb E|J_{1k}|^2+
		\mathbb E|J_{2k}|^2
		\right)
		\le
		C
		\Big(
		N^{-1}+\frac{B_N^2}{N\sqrt{p_1}}
		\Big).
	\end{equation}

	We also estimate the first moment of $\varepsilon_k$ using the weighted second-moment remainder in \eqref{eq:second-moment-polynomial}. First,
	\[
	|\mathbb EA_k|
	=\Big|\frac1N\sum_{i=1}^N R_{ii}^{(k)}\Big|
	\le\frac C{N\sqrt{p_k}}\sum_{i=1}^N H_i
	=\frac{CB_N}{N\sqrt{p_k}}.
	\]
	For $J_{1k}$, conditioning on $\mathbf X_{\neg k}$ and invoking the independence between $\mathbf x_k$ and $\mathbf X_{\neg k}$ yields
	\begin{align*}
		|\mathbb E[J_{1k}\mid\mathbf X_{\neg k}]|
		&=\frac1N\Big|
		\sum_{i,j=1}^N[N^{-1}\mathbf B_k(z)]_{ij}R_{ij}^{(k)}
		\Big|\le\frac C{N\sqrt{p_k}}
		\sum_{i,j=1}^N|[N^{-1}\mathbf B_k(z)]_{ij}|
		\sqrt{H_iH_j}\\
		&\le\frac C{N\sqrt{p_k}}
		\|N^{-1}\mathbf B_k(z)\|_F
		\Big(\sum_{i,j=1}^NH_iH_j\Big)^{1/2}
		\le\frac{C_z\sqrt N B_N}{N\sqrt{p_k}}
		=\frac{C_zB_N}{\sqrt{Np_k}}.
	\end{align*}
	Taking expectations yields the same upper bound for $|\mathbb EJ_{1k}|$. For $J_{2k}$, the trace identity \eqref{eq:trace-Bk} and the minor trace bound \eqref{eq:resolvent-trace-minor} yield
	\[
	|\mathbb EJ_{2k}|
	=\frac1N\Big|
	-1+z\,\mathbb E\big[
	\operatorname{tr}(\mathbf S_{\neg k,\neg k}-z\mathbf I_{D-1})^{-1}
	-\operatorname{tr}(\mathbf S-z\mathbf I_D)^{-1}
	\big]\Big|
	\le\frac1N\Big(1+\frac{|z|}{v_0}\Big).
	\]
	Consequently, since $B_N\ge N$ and $p_k\ge p_1$,
	\begin{equation}\label{eq:epsilon-mean-bound}
		\sup_{1\le k\le D}|\mathbb E\varepsilon_k|
		\le C_z\Big(\frac1N+
		\frac{B_N}{\sqrt{Np_1}}\Big)
		\le C_z\Big(\frac1N+
		\frac{B_N^2}{N\sqrt{p_1}}\Big).
	\end{equation}
	
	Put $a_N(z)\coloneqq1-z-c_N\bigl(1+z\mathbb E[m_{\mathbf S}(z)]\bigr).$ Since $\mathbf S$ is positive semidefinite, we have
	\[
	1+z\mathbb E[m_{\mathbf S}(z)]
	=
	\frac1D
	\mathbb E\operatorname{tr}
	\left[
	\mathbf S(\mathbf S-z\mathbf I_D)^{-1}
	\right],\quad
	\operatorname{Im}
	\bigl\{
	1+z\mathbb E[m_{\mathbf S}(z)]
	\bigr\}
	=
	\frac{v}{D}
	\mathbb E\sum_{i=1}^D
	\frac{\lambda_i(\mathbf S)}
	{|\lambda_i(\mathbf S)-z|^2}
	\ge0.
	\]
	Consequently, $\operatorname{Im}a_N(z)\le-v$ implies $|a_N(z)|^{-1}\le v^{-1}\le v_0^{-1}$ uniformly in $N$, and the denominator in \eqref{eq:schur-stieltjes} equals $a_N(z)+\varepsilon_k$ with $\varepsilon_k$ defined in \eqref{eq:epsilon-new}. Hence
	\begin{equation}\label{eq:MP-residual}
		\mathbb E[m_{\mathbf S}(z)]
		=
		\frac1D\sum_{k=1}^D
		\mathbb E\frac1{a_N(z)+\varepsilon_k},
		\quad
		a_N(z)\mathbb E[m_{\mathbf S}(z)]-1
		=
		-\frac1D\sum_{k=1}^D
		\mathbb E
		\frac{\varepsilon_k}{a_N(z)+\varepsilon_k}.
	\end{equation}
	Moreover, by the inverse matrix formula, $(a_N(z)+\varepsilon_k)^{-1}=[(\mathbf S-z\mathbf I_D)^{-1}]_{kk}$, and therefore $|(a_N(z)+\varepsilon_k)^{-1}| \le \|(\mathbf S-z\mathbf I_D)^{-1}\| \le v^{-1}.$ We then obtain
	\begin{equation*}
		\Big|
		\mathbb E
		\frac{\varepsilon_k}{a_N(z)+\varepsilon_k}
		\Big|
		=
		\Big|
		\frac{\mathbb E\varepsilon_k}{a_N(z)}
		-
		\mathbb E
		\frac{\varepsilon_k^2}
		{a_N(z)\{a_N(z)+\varepsilon_k\}}
		\Big|
		\le
		\frac{|\mathbb E\varepsilon_k|}{|a_N(z)|}
		+
		\frac1{|a_N(z)|}
		\mathbb E
		\frac{|\varepsilon_k|^2}
		{|a_N(z)+\varepsilon_k|}
		\le
		\frac1{v_0}|\mathbb E\varepsilon_k|
		+
		\frac1{v_0^2}\mathbb E|\varepsilon_k|^2.
	\end{equation*}
	By the definition of $a_N(z)$ and \eqref{eq:MP-residual}, we obtain
	\begin{equation}\label{eq:perturbed-MP}
		\begin{aligned}
			&\big|
			c_Nz\{\mathbb E[m_{\mathbf S}(z)]\}^2
			+(z+c_N-1)\mathbb E[m_{\mathbf S}(z)]+1
			\big|
			=\big|a_N(z)\mathbb E[m_{\mathbf S}(z)]-1\big|\\
			&\quad=
			\Big|
			\frac1D\sum_{k=1}^D
			\mathbb E\frac{\varepsilon_k}{a_N(z)+\varepsilon_k}
			\Big|
			\le
			\frac1D\sum_{k=1}^D
			\Big(
			\frac{|\mathbb E\varepsilon_k|}{v_0}
			+\frac{\mathbb E|\varepsilon_k|^2}{v_0^2}
			\Big)
			\le
			C_z\Big(
			\frac1N+\frac{B_N^2}{N\sqrt{p_1}}
			\Big).
		\end{aligned}
	\end{equation}

	The Stieltjes transform $m_{c_N}(z)$ of $F_{c_N}$ satisfies the M--P equation (see Remark~1.1 of Bai and Zhou~\cite{BaiZhou2008})
	\begin{equation}\label{eq:finite-MP-equation}
		c_Nz\,m_{c_N}^2(z)+(z+c_N-1)m_{c_N}(z)+1=0,
	\end{equation}
	of which $m_{c_N}(z)$ is the unique root in $\mathbb C^+$, as shown in the proof of Theorem~1.1 of Bai and Zhou~\cite{BaiZhou2008}. Let $\widetilde m_{c_N}(z)$ denote the other root. Then
	\begin{equation}\label{eq:MP-factorization}
		c_Nz\{\mathbb E[m_{\mathbf S}(z)]\}^2
		+
		(z+c_N-1)\mathbb E[m_{\mathbf S}(z)]
		+1
		=
		c_Nz
		\big\{
		\mathbb E[m_{\mathbf S}(z)]-m_{c_N}(z)
		\big\}
		\big\{
		\mathbb E[m_{\mathbf S}(z)]
		-\widetilde m_{c_N}(z)
		\big\}.
	\end{equation}
	
	To identify the limiting solution, observe that the uniform bound $|\mathbb E[m_{\mathbf S}(z)]|\le v^{-1}$ ensures that every subsequence contains a convergent subsequence. Letting $N\to\infty$ with $B_N^2/(N\sqrt{p_1})\to0$ in \eqref{eq:perturbed-MP} shows that any subsequential limit $m$ satisfies
	\begin{equation}\label{eq:limiting-MP-equation}
		cz\,m^2+(z+c-1)m+1=0.
	\end{equation}
	Since $\mathbb E[m_{\mathbf S}(z)]$ is the Stieltjes transform of the expected empirical spectral distribution, we have $\operatorname{Im}\mathbb E[m_{\mathbf S}(z)]>0$ and hence $\operatorname{Im}m\ge0$. Moreover, $m$ cannot be real, because taking imaginary parts in \eqref{eq:limiting-MP-equation} would yield $m(cm+1)=0$, whereas neither $m=0$ nor $m=-1/c$ satisfies \eqref{eq:limiting-MP-equation}. Thus $m\in\mathbb C^+$, and the uniqueness argument in the proof of Theorem~1.1 of Bai and Zhou~\cite{BaiZhou2008} gives $m=m_c(z)$. Since every convergent subsequence has the same limit, it follows that
	\begin{equation}\label{eq:mean-mc-convergence}
		\mathbb E[m_{\mathbf S}(z)]
		\longrightarrow
		m_c(z).
	\end{equation}
	The same argument applies to the deterministic sequence $m_{c_N}(z)$, yielding $m_{c_N}(z)\to m_c(z)$ via the uniform bound $|m_{c_N}(z)|\le v^{-1}$, the limiting equation \eqref{eq:limiting-MP-equation}, and the uniqueness of the solution in $\mathbb C^+$.
	
	To derive the quantitative estimate, consider the discriminant of the quadratic equation with parameter $c_N$,
	\[
	\Delta_N(z)
	=
	(z+c_N-1)^2-4c_Nz
	=
	\bigl(z-(1+\sqrt{c_N})^2\bigr)
	\bigl(z-(1-\sqrt{c_N})^2\bigr).
	\]
	Because $(1\pm\sqrt{c_N})^2$ are real and $\operatorname{Im}z=v\ge v_0$, the bound $|\Delta_N(z)|\ge v_0^2$ holds. Since $c_N\to c\in(0,\infty)$, there exists a constant $c_z>0$ such that
	\[
	|m_{c_N}(z)-\widetilde m_{c_N}(z)|
	=
	\frac{|\Delta_N(z)|^{1/2}}{c_N|z|}
	\ge c_z>0
	\]
	for all sufficiently large $N$. Combining this inequality with \eqref{eq:mean-mc-convergence} and the limit $m_{c_N}(z)\to m_c(z)$ ensures $|\mathbb E[m_{\mathbf S}(z)]-\widetilde m_{c_N}(z)|\ge c_z/2$ for all sufficiently large $N$. Inserting this lower bound into \eqref{eq:perturbed-MP} alongside \eqref{eq:MP-factorization} establishes
	\begin{equation}
		\label{eq:mean-mcn-rate}
		\big|
		\mathbb E[m_{\mathbf S}(z)]-m_{c_N}(z)
		\big|
		\le
		C_z
		\Big(
		N^{-1}+\frac{B_N^2}{N\sqrt{p_1}}
		\Big).
	\end{equation}

	\medskip
	\noindent\emph{Completion.}
	Combining the fluctuation estimate \eqref{eq:centered-stieltjes-rate} with \eqref{eq:mean-mcn-rate} yields
	\begin{equation*}\label{eq:MP-fixed-z-rate-proof}
		|m_{\mathbf S}(z)-m_{c_N}(z)|
		\le|m_{\mathbf S}(z)-\mathbb E[m_{\mathbf S}(z)]|
		+|\mathbb E[m_{\mathbf S}(z)]-m_{c_N}(z)|
		=O_{\mathbb P}\Big(\frac1N+
		\frac{B_N^2}{N\sqrt{p_1}}\Big),
	\end{equation*}
	which proves \eqref{eq:MP-fixed-z-rate}. 
	
	It remains to establish the almost sure convergence of the empirical spectral distribution for $\mathbf{S}$. Because the preceding argument holds for every fixed $z\in\mathbb C^+$ upon choosing $v_0 < \operatorname{Im}z$, \eqref{eq:centered-stieltjes-as} together with \eqref{eq:mean-mc-convergence} guarantees $m_{\mathbf S}(z)\to m_c(z)$ almost surely for each individual $z\in\mathbb C^+$. Let $\mathcal D\subset\mathbb C^+$ be a countable dense subset. Excluding the union of the associated null sets yields a probability-one event on which $m_{\mathbf S}(z)\to m_c(z)$ holds for all $z\in\mathcal D$. For each $m\ge1$, the bound $|m_{\mathbf S}(z)|\le m$ holds uniformly on the domain $\Omega_m=\{z\in\mathbb C^+:\operatorname{Im}z>1/m,\ |z|<m\}$. By Lemma~2.14 of Bai and Silverstein~\cite{bai2010spectral} (Vitali's convergence theorem), the pointwise convergence extends from $\mathcal D\cap\Omega_m$ to the entirety of $\Omega_m$. Taking $m\to\infty$ establishes almost sure convergence for every $z\in\mathbb C^+$.
	
	Finally, applying Theorem~B.9 of Bai and Silverstein~\cite{bai2010spectral} relating convergence of Stieltjes transforms to weak convergence yields
	\[
	F^{\mathbf S}\Longrightarrow F_c
	\qquad\mathrm{a.s.}
	\]
	This completes the proof.

	\appendix
	\section[Higher-order mixed moments and Gaussian limits]{Higher-order mixed moments and Gaussian limits}
	\label{app:Gaussian}
	
	In this appendix, we extend the vertical central limit theorem of Xi~\cite{Xi2017} for a single normalized short sum to a joint Gaussian limit for any fixed collection of entries of a row vector $\mathbf x_k$, which correspond to pairwise disjoint intervals in our matrix construction with a common random starting point $a_k$.
	These entries correspond to disjoint intervals with a common random starting point. Building on the moment analysis used in the proof of Theorem~\ref{thm:MP}, which requires only second- and fourth-order moment estimates, we derive mixed moment estimates of arbitrary fixed order to establish this joint limit.
	
	Set $H_{\min}\coloneqq\min_{1\le j\le N}H_j$ and $H_{\max}\coloneqq\max_{1\le j\le N}H_j$. Following the growth regime of Xi~\cite{Xi2017}, we impose the uniform conditions $H_{\min}\to\infty$ and $\log H_{\max}=o(\log p_1)$. We also assume that $B_N\le p_1$ for all sufficiently large $N$.

	\begin{proposition}\label{prop:uniform_mixed_moments}
		Suppose that Assumption~\ref{ass:basic} holds, and let $M_0$ be a fixed positive integer. Assuming $B_N\le p_1$ for all sufficiently large $N$, $H_{\min}\to\infty$, and $\log H_{\max}=o(\log p_1)$, there exists a constant $C_{M_0,h}>0$ such that, uniformly for $1\le k\le D$, all integers $1\le q\le M_0$, all distinct indices $1\le j_1<\cdots<j_q\le N$, and all positive integers $m_1,\ldots,m_q$ satisfying $m_1+\cdots+m_q\le M_0$, we have
		\begin{equation}\label{eq:uniform_mixed_moments}
			\bigg|\frac1{p_k}\sum_{a(\mathrm{mod}\,p_k)}
			\prod_{\ell=1}^q
			\xi(a+B_{j_\ell-1},H_{j_\ell};p_k)^{m_\ell}
			-\mathbb E\prod_{\ell=1}^qz_\ell^{m_\ell}\bigg|
			\le C_{M_0,h}\left(
			p_k^{-1/2}\prod_{\ell=1}^qH_{j_\ell}^{m_\ell/2}
			+\sum_{\ell=1}^qH_{j_\ell}^{-1/2}
			\right),
		\end{equation}
		where $(z_1,\ldots,z_q)^\top\sim\mathcal N(\mathbf0,\mathbf I_q)$.
	\end{proposition}
	
	\begin{pf}
		Fix $1\le k\le D$, write $p=p_k$, and set $\sigma_h^2\coloneqq\kappa(h^2)-\kappa(h)^2$. Choose distinct indices $j_1<\cdots<j_q$ and positive integers $m_1,\ldots,m_q$ with $M\coloneqq m_1+\cdots+m_q\le M_0$. Write $\mathbf j=(j_1,\ldots,j_q)$ and $\mathbf m=(m_1,\ldots,m_q)$, and put
		\[
		\Theta_{\mathbf j,\mathbf m}(p)
		\coloneqq\frac1p\sum_{a(\mathrm{mod}\,p)}
		\prod_{\ell=1}^q
		\xi(a+B_{j_\ell-1},H_{j_\ell};p)^{m_\ell}.
		\]
		For $1\le\ell\le q$, let $\mathbf n_\ell=(n_{(\ell,1)},\ldots,n_{(\ell,m_\ell)})\in\{1,\ldots,H_{j_\ell}\}^{m_\ell}$ and $r_{(\ell,s)}=B_{j_\ell-1}+n_{(\ell,s)}$. Expanding the powers gives
		\begin{equation}\label{eq:selected_expansion}
			\Theta_{\mathbf j,\mathbf m}(p)
			=\frac{1}{(\sigma_h^2)^{M/2}
				\prod_{\ell=1}^q H_{j_\ell}^{m_\ell/2}}
			\sum_{\mathbf n_1,\ldots,\mathbf n_q}
			\frac1p\sum_{a(\mathrm{mod}\,p)}
			\prod_{\ell=1}^q\prod_{s=1}^{m_\ell}
			\bigl\{h(\theta_p(a+r_{(\ell,s)}))-\kappa(h)\bigr\}.
		\end{equation}
		Let $r_1,\ldots,r_L$ be the distinct shifts thus selected, and let $\mathcal A_l$ be the set of positions $(\ell,s)$ for which $r_{(\ell,s)}=r_l$. The shifts $r_1,\ldots,r_L$ lie in $[1,B_N]$, and \eqref{eq:shift-incongruence} ensures that they are pairwise incongruent modulo $p$. Moreover, $\sum_{l=1}^L|\mathcal A_l|=M\le M_0$. Hence Lemma~\ref{lem:smooth_shifted_correlation} gives, uniformly in the selected shifts,
		\[
		\frac1p\sum_{a(\mathrm{mod}\,p)}
		\prod_{l=1}^L\bigl\{h(\theta_p(a+r_l))-\kappa(h)\bigr\}^{|\mathcal A_l|}
		=\prod_{l=1}^L\kappa\bigl((h-\kappa(h))^{|\mathcal A_l|}\bigr)
		+O_{M_0,h}(p^{-1/2}).
		\]
		Since the $O_{M_0,h}(p^{-1/2})$ error is uniform over all $\prod_{\ell=1}^q H_{j_\ell}^{m_\ell}$ choices of $\mathbf n_1,\ldots,\mathbf n_q$, substituting the preceding estimate into \eqref{eq:selected_expansion} gives
		\begin{equation}\label{eq:appendix-grouped-moment}
			\Theta_{\mathbf j,\mathbf m}(p)
			=\frac{1}{(\sigma_h^2)^{M/2}
				\prod_{\ell=1}^qH_{j_\ell}^{m_\ell/2}}
			\sum_{\mathbf n_1,\ldots,\mathbf n_q}
			\prod_{l=1}^{L}\kappa\bigl((h-\kappa(h))^{|\mathcal A_l|}\bigr)
			+O_{M_0,h}\Big(p^{-1/2}
			\prod_{\ell=1}^qH_{j_\ell}^{m_\ell/2}\Big).
		\end{equation}
		Here $L$ and $\mathcal A_l$ depend on the selected shifts.
		We now group the main-term summands in \eqref{eq:appendix-grouped-moment} according to the multiplicities $|\mathcal A_1|,\ldots,|\mathcal A_L|$. Whenever $|\mathcal A_l|=1$ for some $l$, the corresponding product vanishes because $\kappa(h-\kappa(h))=0$, so we need only consider configurations in which $|\mathcal A_l|\ge2$ for every $l$. Since the intervals $\mathcal I_{j_1},\ldots,\mathcal I_{j_q}$ are pairwise disjoint, shifts from different intervals cannot coincide, which allows the multiplicities to be counted separately within each interval.
		
		We first consider the pairing configurations, in which every distinct shift has multiplicity two. Such configurations exist only when every $m_\ell$ is even, in which case partitioning the $m_\ell$ positions in each interval $\mathcal I_{j_\ell}$ into $m_\ell/2$ unordered pairs and assigning distinct shifts from $\mathcal I_{j_\ell}$ to these pairs yields
		\begin{equation}\label{eq:appendix-pairing-count}
			\frac{m_\ell!}{2^{m_\ell/2}(m_\ell/2)!}
			\prod_{v=0}^{m_\ell/2-1}(H_{j_\ell}-v)
		\end{equation}
		pairing configurations. For sufficiently large $p_1$, the condition $H_{\min}\to\infty$ gives $H_{\min}\ge M_0$, so $\prod_{v=0}^{m_\ell/2-1}(H_{j_\ell}-v)=H_{j_\ell}!/(H_{j_\ell}-m_\ell/2)!$. Moreover, each pair contributes a factor $\kappa((h-\kappa(h))^2)=\sigma_h^2$, which cancels $(\sigma_h^2)^{M/2}$ in \eqref{eq:appendix-grouped-moment}. Taking the product over $1\le\ell\le q$, we obtain the normalized pairing contribution
		\begin{equation}\label{eq:pairing_selected}
			\prod_{\ell=1}^{q}
			\frac{m_\ell!}{2^{m_\ell/2}(m_\ell/2)!}
			\frac{H_{j_\ell}!}
			{(H_{j_\ell}-m_\ell/2)!H_{j_\ell}^{m_\ell/2}}.
		\end{equation}
		To compare \eqref{eq:pairing_selected} with the Gaussian mixed moments, write
		\[
		\frac{H_{j_\ell}!}
		{(H_{j_\ell}-m_\ell/2)!H_{j_\ell}^{m_\ell/2}}
		=\prod_{v=0}^{m_\ell/2-1}
		\Big(1-\frac{v}{H_{j_\ell}}\Big).
		\]
		Using the inequality $1-\prod_{r=1}^s(1-u_r)\le\sum_{r=1}^s u_r$ for $u_r\in[0,1]$, we first find
		\[
		0\le 1-\prod_{v=0}^{m_\ell/2-1}
		\Big(1-\frac{v}{H_{j_\ell}}\Big)
		\le\sum_{v=0}^{m_\ell/2-1}\frac{v}{H_{j_\ell}}
		=\frac{m_\ell(m_\ell-2)}{8H_{j_\ell}},
		\]
		and applying the same inequality across $1\le\ell\le q$ yields
		\[
		\bigg|\prod_{\ell=1}^q
		\frac{H_{j_\ell}!}
		{(H_{j_\ell}-m_\ell/2)!H_{j_\ell}^{m_\ell/2}}-1\bigg|
		\le\sum_{\ell=1}^q
		\frac{m_\ell(m_\ell-2)}{8H_{j_\ell}}
		\le C_{M_0}\sum_{\ell=1}^qH_{j_\ell}^{-1}.
		\]
		For independent standard Gaussian random variables $z_1,\ldots,z_q$,
		\begin{equation}\label{eq:appendix-gaussian-moments}
			\mathbb E\prod_{\ell=1}^q z_\ell^{m_\ell}
			=
			\begin{cases}
				\displaystyle
				\prod_{\ell=1}^q
				\frac{m_\ell!}
				{2^{m_\ell/2}(m_\ell/2)!},
				&\text{if every $m_\ell$ is even},\\[6pt]
				0,&\text{otherwise}.
			\end{cases}
		\end{equation}
		Consequently, when every $m_\ell$ is even, the normalized pairing contribution \eqref{eq:pairing_selected} differs from \eqref{eq:appendix-gaussian-moments} by $O_{M_0}(\sum_{\ell=1}^q H_{j_\ell}^{-1})$. When at least one $m_\ell$ is odd, no pairing configuration exists and \eqref{eq:appendix-gaussian-moments} also vanishes.
	
		It remains to consider the terms for which every distinct shift has multiplicity at least two, while at least one has multiplicity at least three. For interval $\mathcal I_{j_\ell}$, let $d_\ell$ denote the number of distinct shifts among
		its $m_\ell$ positions. Then $d_\ell\le m_\ell/2$ for every $\ell$, and for at least one index $\ell_0$,
		\[
		d_{\ell_0}\le\Big\lfloor\frac{m_{\ell_0}-1}{2}\Big\rfloor,
		\qquad
		d_{\ell_0}-\frac{m_{\ell_0}}2\le-\frac12.
		\]
		For a fixed multiplicity pattern, there are at most $C_{M_0}$ partitions of the positions into groups of coincident shifts, and hence at most $C_{M_0}\prod_{\ell=1}^qH_{j_\ell}^{d_\ell}$ corresponding shift assignments. Since $\sigma_h^2>0$ depends only on $h$ and the central moments of $h$ under the Sato--Tate measure of order at most $M_0$ are bounded in terms of $M_0$ and $h$, the normalized contribution of this pattern is at most $C_{M_0,h}\prod_{\ell=1}^qH_{j_\ell}^{d_\ell-m_\ell/2}$. Because $H_{j_\ell}\ge1$ and the exponents satisfy $d_\ell-m_\ell/2\le0$ for all $\ell$ with $d_{\ell_0}-m_{\ell_0}/2\le-1/2$, we obtain
		\begin{equation}\label{eq:appendix-nonpairing-sum}
			\prod_{\ell=1}^q H_{j_\ell}^{d_\ell-m_\ell/2}
			\le H_{j_{\ell_0}}^{-1/2}
			\le \sum_{\ell=1}^q H_{j_\ell}^{-1/2}.
		\end{equation}
		Summing over all $O_{M_0}(1)$ multiplicity patterns shows that the total normalized contribution of the non-pairing configurations is $O_{M_0,h}(\sum_{\ell=1}^qH_{j_\ell}^{-1/2})$.
		
		Combining the pairing term, the non-pairing configurations, and the error term in \eqref{eq:appendix-grouped-moment}, we obtain
		\[
		\begin{aligned}
			\bigg|\Theta_{\mathbf j,\mathbf m}(p)
			-\mathbb E\prod_{\ell=1}^qz_\ell^{m_\ell}\bigg|
			&\le C_{M_0,h}\Big(
			p^{-1/2}\prod_{\ell=1}^qH_{j_\ell}^{m_\ell/2}
			+\sum_{\ell=1}^qH_{j_\ell}^{-1}
			+\sum_{\ell=1}^qH_{j_\ell}^{-1/2}\Big)
			\\
			&\le C_{M_0,h}\Big(
			p^{-1/2}\prod_{\ell=1}^qH_{j_\ell}^{m_\ell/2}
			+\sum_{\ell=1}^qH_{j_\ell}^{-1/2}\Big),	
		\end{aligned}
		\]
		where the last inequality follows from $H_{j_\ell}\ge1$. This proves \eqref{eq:uniform_mixed_moments}.
	\end{pf}
	
	As a direct consequence of Proposition~\ref{prop:uniform_mixed_moments},
	we obtain the finite-dimensional Gaussian limit below.
	
	\begin{corollary}\label{cor:finite_dimensional_gaussian}
		Suppose that Assumption~\ref{ass:basic} holds, $B_N\le p_1$ for all sufficiently large $N$, $H_{\min}\to\infty$, and $\log H_{\max}=o(\log p_1)$. Let $q\ge1$ be fixed. For any sequences $k=k(p_1)$ and $1\le j_1=j_1(p_1)<\cdots<j_q=j_q(p_1)\le N$, with $1\le k\le D$, we have $(x_{k j_1},\ldots,x_{k j_q}) \xrightarrow{\mathrm d}\mathcal N(\mathbf0,\mathbf I_q)$ as $p_1\to\infty$.
	\end{corollary}
	
	\begin{pf}
		For any fixed nonnegative integers $m_1,\ldots,m_q$, choose $M_0\ge m_1+\cdots+m_q$. The factors with $m_\ell=0$ can be omitted, and the case in which all exponents vanish is immediate. Applying Proposition~\ref{prop:uniform_mixed_moments} to the remaining indices, we have, uniformly in $k$ and the selected windows,
		\[
		p_k^{-1/2}\prod_{\ell=1}^qH_{j_\ell}^{m_\ell/2}
		\le p_1^{-1/2}H_{\max}^{M_0/2}
		=p_1^{-1/2+o(1)}\to0,
		\qquad
		\sum_{\ell=1}^qH_{j_\ell}^{-1/2}
		\le M_0H_{\min}^{-1/2}\to0.
		\]
		Here the first convergence follows from $\log H_{\max}=o(\log p_1)$, and the second from $H_{\min}\to\infty$. Thus all mixed moments converge to the corresponding Gaussian moments. Since the multivariate normal distribution is determined by its moments, the conclusion follows from the method of moments.
	\end{pf}

	\section*{CRediT authorship contribution statement}
	
	All authors contributed equally to the writing, review, and editing of this manuscript.
	All authors have read and approved the final version of the manuscript.

	\section*{Declaration of generative AI and AI-assisted technologies in the writing process}
	During the preparation of this work, the authors used ChatGPT (developed by OpenAI) to improve the clarity and readability of the manuscript. After using this tool, the authors reviewed and edited the content as needed and take full responsibility for the content of the publication.

	\section*{Acknowledgements}
	The authors are grateful to the Editor, the Associate Editors, and the referees for their review of the paper.

	\bibliographystyle{jmaa-num-alpha}
	
	\bibliography{cas-refs}

\begin{thebibliography}{12}
\expandafter\ifx\csname natexlab\endcsname\relax\def\natexlab#1{#1}\fi
\providecommand{\url}[1]{\texttt{#1}}
\providecommand{\href}[2]{#2}
\providecommand{\path}[1]{#1}
\providecommand{\DOIprefix}{doi:}
\providecommand{\ArXivprefix}{arXiv:}
\providecommand{\URLprefix}{URL: }
\providecommand{\Pubmedprefix}{pmid:}
\providecommand{\doi}[1]{\href{http://dx.doi.org/#1}{\path{#1}}}
\providecommand{\Pubmed}[1]{\href{pmid:#1}{\path{#1}}}
\providecommand{\bibinfo}[2]{#2}
\ifx\xfnm\relax \def\xfnm[#1]{\unskip,\space#1}\fi
\bibitem[{Bai and Silverstein(2010)}]{bai2010spectral}
\bibinfo{author}{Z.~Bai}, \bibinfo{author}{J.~W. Silverstein},
  \bibinfo{title}{Spectral Analysis of Large Dimensional Random Matrices},
  volume~\bibinfo{volume}{20} of \textit{\bibinfo{series}{Springer Series in
  Statistics}}, \bibinfo{edition}{2nd} ed., \bibinfo{publisher}{Springer},
  \bibinfo{address}{New York}, \bibinfo{year}{2010}.
  \DOIprefix\doi{10.1007/978-1-4419-0661-8}.
\bibitem[{Bai and Zhou(2008)}]{BaiZhou2008}
\bibinfo{author}{Z.~Bai}, \bibinfo{author}{W.~Zhou},
\newblock \bibinfo{title}{Large sample covariance matrices without independence
  structures in columns},
\newblock \bibinfo{journal}{Statist. Sinica} \bibinfo{volume}{18}
  (\bibinfo{year}{2008}) \bibinfo{pages}{425--442}.
\bibitem[{Banna(2016)}]{Banna2016}
\bibinfo{author}{M.~Banna},
\newblock \bibinfo{title}{Limiting spectral distribution of {Gram} matrices
  associated with functionals of {$\beta$}-mixing processes},
\newblock \bibinfo{journal}{J. Math. Anal. Appl.} \bibinfo{volume}{433}
  (\bibinfo{year}{2016}) \bibinfo{pages}{416--433}.
  \DOIprefix\doi{10.1016/j.jmaa.2015.07.064}.
\bibitem[{Banna and Merlev\`ede(2015)}]{BannaMerlevede2015}
\bibinfo{author}{M.~Banna}, \bibinfo{author}{F.~Merlev\`ede},
\newblock \bibinfo{title}{Limiting spectral distribution of large sample
  covariance matrices associated with a class of stationary processes},
\newblock \bibinfo{journal}{J. Theoret. Probab.} \bibinfo{volume}{28}
  (\bibinfo{year}{2015}) \bibinfo{pages}{745--783}.
  \DOIprefix\doi{10.1007/s10959-013-0508-x}.
\bibitem[{Fouvry et~al.(2015)Fouvry, Kowalski, and
  Michel}]{FouvryKowalskiMichel2015}
\bibinfo{author}{{\'{E}}.~Fouvry}, \bibinfo{author}{E.~Kowalski}, Ph. Michel,
\newblock \bibinfo{title}{A study in sums of products},
\newblock \bibinfo{journal}{Philos. Trans. R. Soc. A} \bibinfo{volume}{373}
  (\bibinfo{year}{2015}) \bibinfo{pages}{20140309}.
  \DOIprefix\doi{10.1098/rsta.2014.0309}.
\bibitem[{Fouvry et~al.(2017)Fouvry, Kowalski, Michel, Raju, Rivat, and
  Soundararajan}]{FouvryEtAl2017}
\bibinfo{author}{{\'{E}}.~Fouvry}, \bibinfo{author}{E.~Kowalski}, Ph. Michel,
  \bibinfo{author}{C.~S. Raju}, \bibinfo{author}{J.~Rivat},
  \bibinfo{author}{K.~Soundararajan},
\newblock \bibinfo{title}{On short sums of trace functions},
\newblock \bibinfo{journal}{Ann. Inst. Fourier (Grenoble)} \bibinfo{volume}{67}
  (\bibinfo{year}{2017}) \bibinfo{pages}{423--449}.
  \DOIprefix\doi{10.5802/aif.3087}.
\bibitem[{Katz(1988)}]{Katz1988}
\bibinfo{author}{N.~M. Katz}, \bibinfo{title}{Gauss Sums, Kloosterman Sums, and
  Monodromy Groups}, volume \bibinfo{volume}{116} of
  \textit{\bibinfo{series}{Annals of Mathematics Studies}},
  \bibinfo{publisher}{Princeton University Press}, \bibinfo{address}{Princeton,
  NJ}, \bibinfo{year}{1988}.
\bibitem[{Marchenko and Pastur(1967)}]{MarchenkoPastur1967}
\bibinfo{author}{V.~A. Marchenko}, \bibinfo{author}{L.~A. Pastur},
\newblock \bibinfo{title}{Distribution of eigenvalues for some sets of random
  matrices},
\newblock \bibinfo{journal}{Math. USSR-Sb.} \bibinfo{volume}{1}
  (\bibinfo{year}{1967}) \bibinfo{pages}{457--483}.
  \DOIprefix\doi{10.1070/SM1967v001n04ABEH001994}.
\bibitem[{Perret-Gentil(2017)}]{PerretGentil2017}
\bibinfo{author}{C.~Perret-Gentil},
\newblock \bibinfo{title}{Gaussian distribution of short sums of trace
  functions over finite fields},
\newblock \bibinfo{journal}{Math. Proc. Cambridge Philos. Soc.}
  \bibinfo{volume}{163} (\bibinfo{year}{2017}) \bibinfo{pages}{385--422}.
  \DOIprefix\doi{10.1017/S0305004117000020}.
\bibitem[{Xi(2017)}]{Xi2017}
\bibinfo{author}{P.~Xi},
\newblock \bibinfo{title}{Gaussian distributions of {Kloosterman} sums:
  vertical and horizontal},
\newblock \bibinfo{journal}{Ramanujan J.} \bibinfo{volume}{43}
  (\bibinfo{year}{2017}) \bibinfo{pages}{493--511}.
  \DOIprefix\doi{10.1007/s11139-017-9905-6}.
\bibitem[{Yaskov(2016)}]{Yaskov2016}
\bibinfo{author}{P.~Yaskov},
\newblock \bibinfo{title}{Necessary and sufficient conditions for the
  {Mar\v{c}enko--Pastur} theorem},
\newblock \bibinfo{journal}{Electron. Commun. Probab.} \bibinfo{volume}{21}
  (\bibinfo{year}{2016}) \bibinfo{pages}{73}.
  \DOIprefix\doi{10.1214/16-ECP4748}, \bibinfo{note}{8 pp.}
\bibitem[{Yaskov(2022)}]{Yaskov2022Graph}
\bibinfo{author}{P.~Yaskov},
\newblock \bibinfo{title}{Limiting spectral distribution for large sample
  covariance matrices with graph-dependent elements},
\newblock \bibinfo{journal}{Theory Probab. Appl.} \bibinfo{volume}{67}
  (\bibinfo{year}{2022}) \bibinfo{pages}{375--388}.
  \DOIprefix\doi{10.1137/S0040585X97T991003}.

\end{thebibliography}

\end{document}